\documentclass[11pt]{article}
\usepackage[utf8]{inputenc}
\usepackage[T1]{fontenc}
\usepackage{lmodern}
\usepackage{microtype}

\usepackage{graphicx}
\usepackage{booktabs}
\usepackage{enumitem}
\usepackage{xcolor}
\usepackage{authblk}
\usepackage{braket}

\usepackage[numbers,sort&compress]{natbib}

\usepackage{dependencies}

\providecommand{\Bhat}{\widehat{B}}
\newtheorem{boundedprocedure}{Procedure}
\newtheorem{boundedlemma}{Lemma}
\newtheorem{boundedcorollary}{Corollary}

\hypersetup{
    colorlinks=true,
    linkcolor=blue,
    citecolor=blue,
    urlcolor=blue,
    pdftitle={Your Paper Title},
    pdfauthor={First Author et al.}
}

\usepackage[normalem]{ulem}

\title{\textbf{Toward Practical Quantum Interior Point Methods: Numerical Techniques and Applications to Metabolic Networks}}

\author[1]{Pouya Sampourmahani\thanks{Corresponding author: \texttt{pos220@lehigh.edu}}}
\author[2,3]{Ashish Joshi}
\author[1]{Adrian Harkness}
\author[4,5]{Mohammadhossein Mohammadisiahroudi}
\author[2,3]{Takahiko Koyama}
\author[1]{Tam\'as Terlaky}

\affil[1]{Industrial and Systems Engineering, Lehigh University, Bethlehem, PA, USA}
\affil[2]{Human Biology-Microbiome-Quantum Research Center (WPI-Bio2Q), Keio University, Tokyo, Japan}
\affil[3]{Sustainable Quantum Artificial Intelligence Center (KSQAIC), Keio University, Tokyo, Japan}
\affil[4]{Mathematics and Statistics, University of Maryland, Baltimore County, Baltimore, MD, USA}
\affil[5]{Quantum Science Institute, University of Maryland, Baltimore County, Baltimore, MD, USA}

\date{\today}

\begin{document}
\maketitle
\begin{abstract}
Quantum computing has the potential to speed up optimization methods. Quantum computers can be used to solve a linear system of equations via Quantum Linear System Algorithms (QLSAs). QLSAs can be used as a subroutine for algorithms such as interior point methods that require solving a linear system of equations at each iteration. However, practical implementations of QLSAs and quantum interior point methods (QIPMs) remain challenging, as circuit depth and resource requirements can grow substantially for realistic problem instances, posing particular difficulties for near-term quantum devices. In this work, we address these challenges by developing a numerically enhanced QIPM implementation that combines a practical problem formulation with numerical techniques, including preconditioning and iterative refinement, to reduce the burden on the quantum linear system solver. We present this framework for bound-constrained linear optimization problems, which arise in various applications, including biological systems. We then evaluate implementations based on the Harrow-Hassidim-Lloyd and quantum singular value transformation solvers on a GPU-based simulator.
\end{abstract}


\section{Introduction} \label{sec:Introduction}
Constraint-based mathematical modeling provides a systematic framework for studying the behavior of metabolic networks from their underlying biochemical structure. 
These networks describe how a cell converts nutrients into energy, cellular building blocks and by-products, together with the metabolites these reactions consume and produce, and are important in understanding \cite{thiele2010protocol}.
Among the available approaches, flux balance analysis (FBA) has become one of the most widely used methods for predicting steady-state metabolic flux distributions. FBA represents the metabolic network through a stoichiometric matrix and determines a feasible flux distribution by imposing mass-balance constraints together with lower and upper bounds on individual reaction rates. A biologically meaningful linear objective, such as biomass production or production of a target metabolite, is then optimized over the resulting feasible region \cite{Orth2010}.

The mathematical simplicity of FBA is one of its principal advantages. A conventional FBA model can be formulated as a linear optimization problem and can therefore be solved efficiently using optimization software. Nevertheless, metabolic analysis frequently requires considerably more than the solution of a single optimization problem. Reaction knockouts, environmental perturbations, parameter studies, dynamic FBA, and analyses of large or interacting metabolic networks can involve the repeated solution of related optimization problems \cite{Mahadevan2002}. 
Furthermore, the models of human metabolism and its gut microbiome now couple tens of thousands of reactions across many organisms \cite{thiele2020wbm, magnusdottir2017agora, heinken2023agora2}.
These settings have motivated continued interest in computational approaches that can complement established classical methods and potentially provide alternative tools for large-scale metabolic analysis.

Quantum computing has recently emerged as one such direction. Quantum algorithms offer computational primitives whose complexity can depend favorably on problem dimension under suitable structural, conditioning, and data-access assumptions. Of particular relevance to optimization are quantum linear system algorithms (QLSAs), which provide a mechanism for approximately preparing quantum states proportional to the solutions of structured linear systems. Since the solution of linear systems constitutes a major computational component of many interior point methods (IPMs), QLSAs provide a natural starting point for the development of quantum interior point methods (QIPMs).

Application of quantum interior point methods in the context of metabolic network analysis has been done recently by Joshi and Koyama~\cite{JoshiKoyama2026}.
Their work develops a quantum algorithm for solving FBA problems by combining an interior point framework with a quantum linear system procedure based on quantum singular value transformation (QSVT). A central issue identified in their study is the numerical conditioning of the linear systems generated by the optimization method. Their approach employs nullspace projection, which restricts the search to flux distributions that automatically satisfy mass balance, and adaptive regularization to improve the suitability of these systems for quantum solution. The resulting framework demonstrates how quantum linear-algebra techniques can be incorporated into the computational pipeline of metabolic network optimization.

The present work builds on this direction and considers the structure of the FBA optimization problem from the perspective of a QIPM for bound-constrained linear optimization problems. Reaction fluxes naturally possess both lower and upper limits. These bounds represent biological information such as reaction reversibility, nutrient uptake limits, secretion capacities, or experimentally imposed restrictions. Consequently, we express the FBA problem in minimization form as
\begin{align}
\min_{x\in\mathbb{R}^{n}} \quad
    & c^{T}x, \notag\\
\mathrm{s.t.}\quad
    & Ax=b, \notag\\
    & l\leq x\leq u,
\label{eq:fba_problem}
\end{align}
where $A\in\mathbb{R}^{m\times n}$ is the stoichiometric matrix, $x\in\mathbb{R}^{n}$ is the vector of reaction fluxes, $c\in\mathbb{R}^{n}$ defines the objective in minimization form, and $l,u\in\mathbb{R}^{n}$ specify the lower and upper flux bounds. For a biological objective that maximizes $c_{\mathrm{bio}}^T x$, we set $c=-c_{\mathrm{bio}}$; minimizing $c^T x$ then preserves the maximizing flux distributions, with the reported biological objective equal to $-c^T x$. For the conventional steady-state FBA formulation, the right-hand side is typically $b=0$.

Rather than reformulating \eqref{eq:fba_problem} into a standard-form significantly larger linear program, we preserve its bounded structure and develop a primal-dual QIPM directly for problems with two-sided variable bounds. This formulation allows the biological flux constraints to remain explicit throughout the optimization procedure and provides a Newton system adapted to the bounded problem structure. The resulting system is then solved using a QLSA within the QIPM framework.

An important consideration in this setting is that the effectiveness of a QLSA depends not only on the dimension of the linear system but also strongly on its numerical properties. In particular, the condition number can substantially influence the resources required by the QLSA, as its cost grows at least linearly with the condition number \cite{costa2022}.
Moreover, the linear systems generated by an IPM evolve from iteration to iteration and may become increasingly difficult to solve as the algorithm approaches an optimal solution. For this reason, preconditioning constitutes an important component of the proposed methodology.

In this work, we combine the bounded QIPM formulation with a basis-preconditioning strategy designed for the linear systems generated during the interior point iterations. The preconditioner is based on a maximum-volume basis selection procedure and is applied to the system that is ultimately passed to the quantum linear solver. This allows the conditioning of the relevant Newton systems to be addressed dynamically during the optimization procedure rather than solely through preprocessing of the original stoichiometric matrix.

The main contributions of this work can be summarized as follows:
\begin{enumerate}
    \item We formulate the FBA problem within a primal-dual bounded QIPM that handles lower and upper reaction-flux bounds directly.

    \item We incorporate the maximum volume basis-preconditioning strategy to improve the numerical conditioning of the systems encountered by the quantum linear solver, and iterative refinement to mitigate the dependence on the precision of the solution.

    \item We evaluate the resulting framework on metabolic network optimization problems and investigate both optimization convergence and the conditioning behavior of the associated linear systems.

    \item We evaluate the performance of two well-known QLSAs: Harrow-Hassidim-Lloyd (HHL) and QSVT algorithms.
\end{enumerate}

The purpose of this work is not to claim an immediate computational advantage over established classical FBA solvers. Rather, we study the algorithmic and numerical requirements for integrating a bounded metabolic optimization model with quantum linear system algorithms. In particular, the proposed framework provides a setting in which the effects of problem structure, interior point convergence, linear system conditioning, and quantum solution accuracy can be investigated jointly. It should be highlighted that our quantum IPM scheme is similar to the quantized version of the basis-preconditioned IPM of Schork and Gondzio~\cite{schork2020implementation}.


The remainder of the paper is organized as follows. Section~\ref{sec:preliminaries} introduces the metabolic optimization model and the quantum-computing background. Section~\ref{sec:QIPM4BLO} derives bounded normal equations system (B-NES) and bounded modified normal equations system (B-MNES,)  develops the maximum volume preconditioner, and establishes the direction-recovery and inexactness relations. Section~\ref{sec:convergence-complexity} establishes neighborhood preservation and states the assumptions underlying the iteration and solver complexity bounds. Section~\ref{sec:qlsa-development} presents the HHL and QSVT constructions used to solve the reduced systems. Section~\ref{sec:iterative-refinement} discusses iterative refinement and its relation to the accuracy required by the bounded QIPM. Numerical results are organized in Section~\ref{sec:Results}, followed by the discussion and conclusions in Sections~\ref{sec:Discussion} and~\ref{sec:Conclusion}.

\section{Preliminaries}
\label{sec:preliminaries}

This section introduces the basic notation and background required for the development of the bound-constrained QIPM. We first summarize the FBA formulation used throughout the paper and then briefly review quantum linear system algorithms and their role within QIPMs. The detailed primal-dual derivation, Newton equations, and preconditioning procedure are deferred to the subsequent sections.

\subsection{Flux Balance Analysis}
\label{subsec:fba}

Consider a metabolic network containing $m$ metabolites and $n$ biochemical reactions. The network is represented by the stoichiometric matrix
\begin{align*}
A\in\mathbb{R}^{m\times n},
\end{align*}
whose entry $A_{ij}$ represents the stoichiometric coefficient of metabolite $i$ in reaction $j$. Negative coefficients correspond to consumption of a metabolite, whereas positive coefficients correspond to its production.

\noindent Let
\begin{align*}
x\in\mathbb{R}^{n}
\end{align*}
denote the vector of reaction fluxes. Under the quasi-steady-state assumption used in FBA, intracellular metabolites transients are fast compared with cell growth and do not accumulate over the time scale represented by the model \cite{varma1994, Orth2010}. The corresponding mass-balance constraints are written as
\begin{align*}
Ax=b.
\end{align*}
In conventional steady-state FBA, $b=0$. We retain the more general notation $b$ throughout the optimization development.

The stoichiometric constraints alone generally admit many feasible flux distributions. In the minimization convention used here, FBA therefore minimizes a prescribed linear objective,
\begin{align*}
c^Tx,
\end{align*}
where $c\in\mathbb{R}^{n}$ represents the objective coefficients in minimization form. For example, maximizing the flux through a biomass pseudo-reaction is represented by assigning $-1$ to its coefficient in $c$ and zero to the other coefficients \cite{Orth2010}.

Each reaction flux is additionally restricted by lower and upper bounds,
\begin{align*}
l_i\leq x_i\leq u_i,
\qquad
i=1,\ldots,n.
\end{align*}
These bounds can represent reaction reversibility, substrate availability, uptake or secretion limits, and other physiological or experimentally imposed restrictions.

The FBA problem considered in this work is therefore the bounded linear optimization problem,
\begin{align}
\min_x \quad
    & c^Tx, \notag\\
\mathrm{s.t.}\quad
    & Ax=b, \notag\\
    & l\leq x\leq u.
\label{eq:fba_bounded_lp}
\end{align}
Reversible reactions take negative lower bounds while irreversible reactions are bounded by $l_j=0$. Reactions without a known capacity are conventionally given large bounds, such as $\pm1000$, instead of infinite bounds.

The formulation \eqref{eq:fba_bounded_lp} is particularly suitable for the development considered here because the two-sided bounds are intrinsic to the metabolic model. Rather than introducing additional variables to convert these constraints into a generic standard form, the bound-constrained QIPM developed in Section~\ref{sec:QIPM4BLO} operates directly on this representation.

We assume that redundant equality constraints have been removed when necessary and
\begin{align*}
\operatorname{rank}(A)=m\leq n.
\end{align*}
This assumption is standard in the subsequent linear-algebra development and can be enforced by preprocessing the equality-constraint system. Additional assumptions required for the interior point method are stated where they are used.

\subsection{Quantum linear system Algorithms}
\label{subsec:qlsa}

Quantum linear system algorithms (QLSAs) provide a fundamental computational primitive for many quantum optimization algorithms. Consider a linear system,
\begin{align*}
Mz=\sigma,
\end{align*}
where $M\in\mathbb{C}^{N\times N}$ is a nonsingular matrix. Throughout the paper, $M$, $z$, and $\sigma$ are reserved for a linear system coefficient matrix, solution vector, and right-hand side, respectively; they are distinct from the FBA quantities $A$, $x$, and $b$. Subscripts and hats distinguish specific systems and transformations of these data. Rather than explicitly returning every component of the classical solution $z$, a QLSA aims to prepare a quantum state proportional to the solution,
\begin{align*}
\ket{z}
\propto
M^{-1} \ket{\sigma}.
 \end{align*}

The HHL algorithm introduced by Harrow, Hassidim, and Lloyd \cite{Harrow2009} provided an early demonstration that quantum algorithms can exhibit a favorable dependence on the dimension of certain structured linear systems. Subsequent developments have substantially improved the dependence on accuracy and generalized the underlying techniques, including approaches based on linear combinations of unitaries and quantum singular value transformation \cite{ChildsKothariSomma2017, Gilyen2019}.

The potential efficiency of a QLSA depends on several properties of the linear system and its representation. These include matrix sparsity or the availability of an efficient matrix block-encoding, the preparation of the right-hand-side state, the desired accuracy, and the condition number of the coefficient matrix. For a nonsingular matrix $M$, the spectral condition number is
\begin{align*}
\kappa(M)
=
\|M\|_2\|M^{-1}\|_2.
\end{align*}

Large condition numbers generally make quantum linear system solution more demanding. This issue is particularly relevant for interior point methods because their linear systems change during the optimization process and may become increasingly ill-conditioned near an optimal solution. Consequently, controlling the conditioning of the linear systems presented to the QLSA is an important consideration in the design of a practical QIPM.

A further distinction from conventional classical linear system solution is that a QLSA produces a quantum state rather than a complete classical solution vector. If the subsequent algorithm requires all entries of the solution, additional measurements or reconstruction procedures are needed. Therefore, complexity estimates for QLSA-based optimization methods must distinguish the cost of preparing the solution state from the cost of extracting the classical information required by the IPM.

\subsection{Quantum Interior Point Methods}
\label{subsec:qipm_background}

Interior point methods solve constrained optimization problems through a sequence of iterates that approach an optimal solution while remaining in the interior of the feasible region or an appropriate neighborhood of the central path. At each iteration, a Newton-type system is solved to determine a search direction. For large optimization problems, this linear-algebra step frequently constitutes the dominant computational component of the method.

Quantum interior point methods seek to accelerate or otherwise modify this step by replacing a classical linear system solver with a QLSA. Early work demonstrated this idea for linear and semidefinite optimization \cite{KerenidisPrakash2020}, and subsequent research has investigated issues including inexact quantum solutions, alternative Newton formulations, iterative refinement, and preconditioning~\cite{Mohammadisiahroudi2024JOTA, Mohammadisiahroudi2025SIOPT, mohammadisiahroudi2025quantum, wu2026quantum}.

At a high level, the QIPM considered in this work follows a hybrid classical--quantum structure. The interior point method maintains the optimization iterates, evaluates feasibility and optimality measures, and determines the progression toward the solution. The computationally intensive linear system associated with the Newton direction is instead supplied to a quantum linear system solver. The resulting solution information is then used to construct the search direction and update the optimization variables.

The accuracy required from the quantum linear system solve is coupled to the convergence requirements of the interior point method. An approximate solution may be sufficient, provided that the resulting direction satisfies appropriate inexactness conditions. At the same time, the numerical conditioning of the Newton system directly influences the difficulty of the quantum solve. These considerations motivate the use of a Newton formulation and preconditioning strategy specifically designed with the QLSA in mind.

For the FBA problem \eqref{eq:fba_bounded_lp}, the presence of explicit lower and upper flux bounds leads naturally to a bounded primal-dual formulation. The next section develops this formulation in detail, derives the corresponding Newton equations, and identifies the reduced linear system used by the quantum solver. The subsequent preconditioning development then addresses the conditioning of that system during the interior point iterations.

\section{Interior Point Method for Bound-constrained Linear Optimization Problems} \label{sec:QIPM4BLO}
\subsection{Derivation of Bounded Normal Equations System}

Recall the bounded linear optimization problem
\begin{align}
\begin{aligned}
\min_{x\in\mathbb{R}^n}\quad & c^T x\\
\mathrm{s.t.}\quad & Ax=b,\\
& l\leq x\leq u,
\end{aligned}
\label{eq:bounded-lo}
\end{align}
where $A\in\mathbb{R}^{m\times n}$, $b\in\mathbb{R}^m$, $c,l,u\in\mathbb{R}^n$, and $l<u$ component-wise. We assume throughout this section that $A$ has full row rank and that the iterates remain strictly feasible with respect to the bound constraints. The lower and upper bound slacks are denoted by
\begin{align*}
x_l:=x-l>0,\qquad x_u:=u-x>0.
\end{align*}
The corresponding dual variables associated with the lower and upper bounds are denoted by $s_l>0$ and $s_u>0$, respectively. For the minimization convention in \eqref{eq:bounded-lo}, the Lagrangian is
\begin{align*}
\mathcal{L}(x,y,s_l,s_u)
&=c^T x+y^T(b-Ax)+s_l^T(l-x)+s_u^T(x-u).
\end{align*}
Thus the dual problem is
\begin{align*}
\max_{y,s_l,s_u}\quad & b^T y+l^T s_l-u^T s_u, \notag\\
\mathrm{s.t.}\quad & A^T y+s_l-s_u=c, \notag\\
& s_l,s_u\geq 0,
\end{align*}
where $y\in\mathbb{R}^m$ is unrestricted. Together with $l\leq x\leq u$ and $s_l,s_u\geq0$, the primal--dual optimality equations are
\begin{align}
Ax &= b, \label{eq:kkt-primal}\\
A^T y+s_l-s_u &= c, \label{eq:kkt-dual}\\
X_ls_l &= 0, \label{eq:kkt-lower-comp}\\
X_us_u &= 0, \label{eq:kkt-upper-comp}
\end{align}
where
\begin{align*}
X_l:=\operatorname{diag}(x_l),\qquad X_u:=\operatorname{diag}(x_u).
\end{align*}
An interior point method replaces the complementarity equations with perturbed equations
\begin{align}
X_ls_l=\tau_l,\qquad X_us_u=\tau_u,
\label{eq:perturbed-comp}
\end{align}
where $\tau_l,\tau_u>0$ are centering and correction vectors. In the simplest short-step or long-step setting, one may take $\tau_l=\tau_u=\beta_1\mu\mathbf{1}$, with $0<\beta_1<1$ and
\begin{align*}
\mu
=
\frac{x_l^T s_l+x_u^T s_u}{2n}.
\end{align*}

At a strictly interior iterate $(x,y,s_l,s_u)$, define the residuals
\begin{align*}
r_p &:= b-Ax, \\
r_d &:= c-A^T y-s_l+s_u, \\
r_l &:= \tau_l-X_ls_l, \\
r_u &:= \tau_u-X_us_u. 
\end{align*}
The Newton direction $(\Delta x,\Delta y,\Delta s_l,\Delta s_u)$ is obtained by linearizing
\eqref{eq:kkt-primal}--\eqref{eq:perturbed-comp}. Since $x_l=x-l$ and $x_u=u-x$, the corresponding slack variations are
\begin{align*}
\Delta x_l=\Delta x,\qquad \Delta x_u=-\Delta x.
\end{align*}
Therefore, the Newton equations are
\begin{align}
A\Delta x &= r_p, \label{eq:newton-primal}\\
A^T\Delta y+\Delta s_l-\Delta s_u &= r_d, \label{eq:newton-dual}\\
S_l\Delta x+X_l\Delta s_l &= r_l, \label{eq:newton-lower}\\
-S_u\Delta x+X_u\Delta s_u &= r_u, \label{eq:newton-upper}
\end{align}
where
\begin{align*}
S_l:=\operatorname{diag}(s_l),\qquad S_u:=\operatorname{diag}(s_u).
\end{align*}
The system \eqref{eq:newton-primal}--\eqref{eq:newton-upper} has dimension $m+3n$. Directly solving this system is undesirable when $n$ is large, and it is particularly unsuitable for a quantum linear system solver because the quantum state dimension would scale with the number of primal variables. The goal is therefore to eliminate the bound-dual directions $\Delta s_l$ and $\Delta s_u$, and obtain a reduced system in the equality-dual direction $\Delta y\in\mathbb{R}^m$.

From \eqref{eq:newton-lower} and \eqref{eq:newton-upper}, we obtain
\begin{align}
\Delta s_l &= X_l^{-1}r_l-X_l^{-1}S_l\Delta x, \label{eq:dzl-elimination}\\
\Delta s_u &= X_u^{-1}r_u+X_u^{-1}S_u\Delta x. \label{eq:dzu-elimination}
\end{align}
Substituting \eqref{eq:dzl-elimination}--\eqref{eq:dzu-elimination} into \eqref{eq:newton-dual} gives
\begin{align}
\left(X_l^{-1}S_l+X_u^{-1}S_u\right)\Delta x
-
A^T\Delta y
=
-r_d+X_l^{-1}r_l-X_u^{-1}r_u.
\label{eq:theta-system}
\end{align}
Define
\begin{align*}
\Theta:=X_l^{-1}S_l+X_u^{-1}S_u,
\qquad
D^2:=\Theta^{-1},\qquad D:=\Theta^{-1/2},
\end{align*}
and
\begin{align*}
g:=-r_d+X_l^{-1}r_l-X_u^{-1}r_u.
\end{align*}
Since $x_l,x_u,s_l,s_u$ are strictly positive, $\Theta$ is positive diagonal and hence nonsingular. Equation \eqref{eq:theta-system} yields
\begin{align}
\Delta x=D^2(g+A^T\Delta y).
\label{eq:dx-dy-relation}
\end{align}
Substitution into the primal Newton equation \eqref{eq:newton-primal} gives
\begin{align*}
A D^2(g+A^T\Delta y)=r_p.
\end{align*}
Equivalently,
\begin{align}
\left(AD^2A^T\right)\Delta y
=
r_p-AD^2g.
\label{eq:bounded-nes}
\end{align}
Equation~\eqref{eq:bounded-nes} is the bounded normal equations system (B-NES). Its basis-transformed form, derived below, is the bounded modified normal equations system (B-MNES). To distinguish the unpreconditioned normal-equations data from the generic system data, let
\begin{align*}
M_{\mathrm{NES}}:=AD^2A^T,
\qquad
\sigma_{\mathrm{NES}}:=r_p-AD^2g.
\end{align*}
Then the reduced Newton system is simply
\begin{align}
M_{\mathrm{NES}} ~\Delta y=\sigma_{\mathrm{NES}}.
\label{eq:nes-compact}
\end{align}
It is easy to verify that matrix $M_{\mathrm{NES}}$ is symmetric positive definite, making it a Hermitian matrix. Further, the dimension of \eqref{eq:nes-compact} is $m$, the number of equality constraints. This reduction is essential in the present quantum setting because the quantum linear system solver acts on the normal-equations space rather than on the full primal--dual Newton system.

The diagonal entries of $D^2$ are given explicitly by
\begin{align*}
d_j^2
=
\left(
\frac{s_{l,j}}{x_j-l_j}
+
\frac{s_{u,j}}{u_j-x_j}
\right)^{-1}
=
\frac{(x_j-l_j)(u_j-x_j)}
{s_{l,j}(u_j-x_j)+s_{u,j}(x_j-l_j)}.
\end{align*}
This expression shows that the bounded normal-equations scaling depends simultaneously on the distance of $x_j$ from both bounds and on the two associated bound-dual variables. Consequently, the conditioning of $M_{\mathrm{NES}}$ is governed by the weighted equality matrix $AD$, not merely by the original equality matrix $A$.

\subsection{Maximum Volume Preconditioning and the Bounded MNES}
\label{subsec:maxvol-preconditioning}

Even if the equality matrix is preprocessed so that its rows are well-conditioned, the matrix $M_{\mathrm{NES}}=AD^2A^T$ may still be ill-conditioned because the diagonal matrix $D^2$ changes at every interior point iteration. In particular,
\begin{align*}
M_{\mathrm{NES}}=(AD)(AD)^T,
\end{align*}
so the conditioning of the NES depends on the scaled column geometry of $AD$. This motivates a basis preconditioner constructed from a maximum-volume basis of the scaled matrix.

Let $\mathcal{B}\subset\{1,\ldots,n\}$ be a basis index set with $|\mathcal{B}|=m$. We write
\begin{align*}
A_{\Bhat}:=A_{[:,\mathcal{B}]},
\qquad
D_{\Bhat}:=\operatorname{diag}(d_j:j\in\mathcal{B}).
\end{align*}
The scaled basis matrix is
\begin{align*}
C:=A_{\Bhat}D_{\Bhat}.
\end{align*}
A maximum volume (MaxVol) basis~\cite{schork2020implementation} aims to choose $\mathcal{B}$ such that the absolute determinant of $C$ is large among candidate bases. Equivalently, when nonbasis columns are expressed in scaled basis coordinates, the entries of the resulting tableau should be controlled. The relevant tableau is
\begin{align}
T
=
D_{\Bhat}^{-1}A_{\Bhat}^{-1}AD.
\label{eq:maxvol-tableau}
\end{align}
If an entry of $T$ has large magnitude, exchanging the corresponding basis column with the associated nonbasis column can increase the scaled basis volume. The number of accepted exchanges is reported in the implementation as the number of MaxVol pivots. These pivots are basis exchanges for the preconditioner; they are not simplex pivots and do not correspond to interior point iterations.

Given the selected basis, define the left preconditioning factor
\begin{align*}
P:=D_{\Bhat}^{-1}A_{\Bhat}^{-1}.
\end{align*}
The bounded MNES is obtained by applying the MaxVol-based symmetric congruence to the NES matrix:
\begin{align*}
\widehat M
=
PM_{\mathrm{NES}}P^T
=
D_{\Bhat}^{-1}A_{\Bhat}^{-1}
\left(AD^2A^T\right)
A_{\Bhat}^{-T}D_{\Bhat}^{-1}.
\end{align*}
The right-hand side is transformed consistently as
\begin{align*}
\widehat\sigma
=
P\sigma_{\mathrm{NES}}
=
D_{\Bhat}^{-1}A_{\Bhat}^{-1}(r_p-AD^2g).
\end{align*}
The system supplied to the quantum linear system solver is therefore
\begin{align}
\widehat M z=\widehat\sigma.
\label{eq:qlsa-system}
\end{align}
The matrix $\widehat M$ is symmetric positive definite whenever $M_{\mathrm{NES}}$ is symmetric positive definite and $P$ is nonsingular. Hence the congruence preserves definiteness while changing the spectrum seen by the quantum solver. The resulting reduced system can be treated by HHL or QSVT. Section~\ref{sec:qlsa-development} develops both approaches, including a QSVT construction that uses a rectangular factor of $\widehat M$.

\subsection{Recovery of the Primal--Dual Newton Direction}
\label{subsec:direction-recovery}

For an exact solution of \eqref{eq:qlsa-system}, the vector $z$ is an auxiliary variable associated with the preconditioned system. Since
\begin{align*}
\widehat M=PM_{\mathrm{NES}}P^T,
\qquad
\widehat\sigma=P\sigma_{\mathrm{NES}},
\end{align*}
the original equality-dual Newton direction is recovered by
\begin{align}
\Delta y=P^T z
=
A_{\Bhat}^{-T}D_{\Bhat}^{-1}z.
\label{eq:dy-recovery}
\end{align}
After $\Delta y$ is obtained, the primal direction is recovered from the eliminated relation \eqref{eq:dx-dy-relation}:
\begin{align}
\Delta x=D^2(g+A^T\Delta y).
\label{eq:dx-recovery}
\end{align}
The lower- and upper-bound dual directions are then obtained by back-substitution:
\begin{align}
\Delta s_l=X_l^{-1}r_l-X_l^{-1}S_l\Delta x,
\label{eq:dzl-recovery}\\
\Delta s_u=X_u^{-1}r_u+X_u^{-1}S_u\Delta x.
\label{eq:dzu-recovery}
\end{align}
Equations \eqref{eq:dy-recovery}--\eqref{eq:dzu-recovery} recover the exact Newton direction when the MaxVol-preconditioned reduced system is solved exactly. For an inexact solve, the following correction preserves both feasibility Newton equations and confines the linear-solve residual to complementarity.

\subsection{Inexact Newton Directions with Complementarity Residuals}
\label{subsec:inexact-correction}

An inexact solution of the bounded MNES generally induces a residual in the primal Newton equation. A correction supported on the basis indices eliminates this residual while preserving the dual Newton equation. The resulting inexactness is confined to the lower- and upper-bound complementarity equations.

Throughout this subsection, the iteration index is suppressed. Let $(x,y,s_l,s_u)$ be a strictly interior iterate, let $\mathcal{B}$ define a nonsingular basis matrix $A_{\Bhat}$, and let $\varepsilon_{\mathrm{lin}}>0$ denote the prescribed tolerance for the preconditioned linear system residual. The matrices $D$, $P$, and $\widehat M$, and the vectors $g$ and $\widehat\sigma$, are defined as above.

\begin{boundedprocedure}[Inexact bounded MNES direction]
\label{proc:bounded-inexact-direction}
\normalfont
The direction $(\Delta x,\Delta y,\Delta s_l,\Delta s_u)$ is constructed as follows.
\begin{enumerate}[label=\textbf{Step \arabic*.},leftmargin=*,align=left]
    \item Compute an approximate solution $z$ of the bounded MNES satisfying
    \begin{align*}
    \widehat Mz=\widehat\sigma+\widehat r,
    \qquad \|\widehat r\|_2\leq\varepsilon_{\mathrm{lin}}.
    \end{align*}

    \item Recover the equality-dual direction
    \begin{align*}
    \Delta y=P^Tz=A_{\Bhat}^{-T}D_{\Bhat}^{-1}z.
    \end{align*}

    \item Construct the basis-supported correction $h\in\mathbb{R}^n$ by
    \begin{align}
    h_{\mathcal{B}}=D_{\Bhat}\widehat r,
    \qquad h_j=0\quad (j\notin\mathcal{B}).
    \label{eq:correction-vector}
    \end{align}

    \item Form the uncorrected primal direction
    \begin{align*}
    \Delta x^{(0)}=D^2(g+A^T\Delta y)
    \end{align*}
    and compute the bound-dual directions
    \begin{align}
    \Delta s_l&=X_l^{-1}r_l-X_l^{-1}S_l\Delta x^{(0)},
    \label{eq:inexact-dzl-recovery}\\
    \Delta s_u&=X_u^{-1}r_u+X_u^{-1}S_u\Delta x^{(0)}.
    \label{eq:inexact-dzu-recovery}
    \end{align}

    \item Define the corrected primal direction by
    \begin{align}
    \Delta x=\Delta x^{(0)}-h,
    \label{eq:basis-residual-correction}
    \end{align}
    retaining the directions $\Delta y$, $\Delta s_l$, and $\Delta s_u$ obtained in Steps~2 and~4.
\end{enumerate}
\end{boundedprocedure}

\begin{proposition}[Residual transfer]
\label{prop:bounded-residual-transfer}
In exact arithmetic, the direction generated by Procedure~\ref{proc:bounded-inexact-direction} satisfies
\begin{align}
A\Delta x&=r_p,
\label{eq:primal-after-correction}\\
A^T\Delta y+\Delta s_l-\Delta s_u&=r_d,
\label{eq:dual-after-correction}\\
S_l\Delta x+X_l\Delta s_l&=r_l-S_lh,
\label{eq:lower-comp-after-correction}\\
-S_u\Delta x+X_u\Delta s_u&=r_u+S_uh.
\label{eq:upper-comp-after-correction}
\end{align}
Consequently, the inexact bounded MNES solution introduces no residual in either feasibility Newton equation. Its contribution to the complementarity equations is
\begin{align}
\rho_c:=\begin{pmatrix}-S_lh\\ S_uh\end{pmatrix}.
\label{eq:complementarity-error}
\end{align}
\end{proposition}

\begin{proof}
The identities $\widehat M=PM_{\mathrm{NES}}P^T$, $\widehat\sigma=P\sigma_{\mathrm{NES}}$, and $\Delta y=P^Tz$ imply
\begin{align*}
M_{\mathrm{NES}}\Delta y-\sigma_{\mathrm{NES}}=P^{-1}\widehat r
=A_{\Bhat}D_{\Bhat}\widehat r=Ah.
\end{align*}
Since $\sigma_{\mathrm{NES}}=r_p-AD^2g$, the uncorrected primal direction satisfies
\begin{align*}
A\Delta x^{(0)}
=AD^2g+M_{\mathrm{NES}}\Delta y
=r_p+Ah.
\end{align*}
Equation~\eqref{eq:basis-residual-correction} therefore yields $A\Delta x=r_p$.

For the dual equation, $\Theta D^2=I$ and the definition of $g$ give
\begin{align*}
A^T\Delta y+\Delta s_l-\Delta s_u
&=A^T\Delta y+X_l^{-1}r_l-X_u^{-1}r_u-\Theta\Delta x^{(0)}\\
&=X_l^{-1}r_l-X_u^{-1}r_u-g\\
&=r_d.
\end{align*}
The primal correction leaves this identity unchanged. Finally, substitution of \eqref{eq:inexact-dzl-recovery}--\eqref{eq:basis-residual-correction} into the complementarity blocks yields
\begin{align*}
S_l\Delta x+X_l\Delta s_l
&=S_l(\Delta x^{(0)}-h)+r_l-S_l\Delta x^{(0)}
=r_l-S_lh,\\
-S_u\Delta x+X_u\Delta s_u
&=-S_u(\Delta x^{(0)}-h)+r_u+S_u\Delta x^{(0)}
=r_u+S_uh.
\end{align*}
The proof is complete.
\end{proof}

For a common step length $\alpha$, Proposition~\ref{prop:bounded-residual-transfer} implies
\begin{align}
r_p^+=(1-\alpha)r_p,
\qquad r_d^+=(1-\alpha)r_d.
\label{eq:feasibility-residual-update}
\end{align}
Thus, primal and dual equality feasibility are preserved whenever the current iterate is feasible. At an infeasible iterate, both residuals satisfy the same contraction identities as for an exact Newton direction. The tolerance $\varepsilon_{\mathrm{lin}}$ is selected in accordance with the IPM's required bound on $\rho_c$ and its central-path neighborhood conditions.
From \eqref{eq:correction-vector} and \eqref{eq:complementarity-error},
\begin{align*}
\|\rho_c\|_2&\leq\Lambda_c\|\widehat r\|_2,
&\Lambda_c&:=\max_{i\in\mathcal B}d_i\sqrt{s_{l,i}^2+s_{u,i}^2}.
\end{align*}
Thus, if the IPM requires $\|\rho_c\|_2\leq\eta\mu$ for a prescribed $0<\eta<1$, a sufficient absolute solve tolerance is
\begin{align}
\varepsilon_{\mathrm{lin}}\leq\frac{\eta\mu}{\Lambda_c}.
\label{eq:linear-tolerance-budget}
\end{align}
This bound links the linear solve to the prescribed complementarity budget; it does not by itself establish convergence of the QIPM.

Algorithm~\ref{alg:bounded-mnes-maxvol} combines the construction of the bounded MNES with Procedure~\ref{proc:bounded-inexact-direction} at a single interior point iteration. Step-length selection, neighborhood control, and the barrier update are performed classically through IPM.

\subsection{Conditioning Considerations}
\label{subsec:conditioning-considerations}

The equality matrix can be row-scaled or row-whitened before the interior point method is applied to help mitigate the condition number of the systems we solve. For example, replacing
\begin{align*}
A x=b
\end{align*}
by
\begin{align*}
(RA)x=Rb
\end{align*}
with $R=(AA^T)^{-1/2}$ yields a matrix $RA$ with orthonormal rows when $A$ has full row rank. This preprocessing can remove ill-conditioning caused by the equality constraints themselves. However, it does not generally control the condition number of the NES, since
\begin{align*}
M_{\mathrm{NES}}=AD^2A^T
\end{align*}
depends on the IPM diagonal $D^2$. Even if $AA^T=I$, the matrix $AD^2A^T$ can be ill-conditioned when the entries of $D^2$ vary significantly. This behavior is expected for bounded problems, especially when some variables approach their lower or upper bounds or when artificial large bounds are introduced to replace originally infinite bounds.

Consequently, the role of MaxVol preconditioning is complementary to any preprocessing of $A$. Row preprocessing improves the geometry of the equality constraints, whereas MaxVol preconditioning acts on the weighted matrix $AD$ that appears in the Newton system. The condition number of the reduced system is
\begin{align*}
\kappa(\widehat M)
=
\kappa\!\left(
D_{\Bhat}^{-1}A_{\Bhat}^{-1}
AD^2A^T
A_{\Bhat}^{-T}D_{\Bhat}^{-1}
\right).
\end{align*}
This quantity affects the difficulty of the B-MNES.

\begin{algorithm}[t]
\caption{Bounded MNES direction with MaxVol preconditioning}
\label{alg:bounded-mnes-maxvol}
\begin{algorithmic}[1]
\Require $A,b,c,l,u$, current iterate $(x,y,s_l,s_u)$, perturbation vectors $\tau_l,\tau_u$, basis index set $\mathcal{B}$, tolerance $\varepsilon_{\mathrm{lin}}>0$
\Ensure Inexact Newton direction $(\Delta x,\Delta y,\Delta s_l,\Delta s_u)$ satisfying \eqref{eq:primal-after-correction}--\eqref{eq:upper-comp-after-correction}
\State $x_l\gets x-l$, \quad $x_u\gets u-x$
\State $X_l\gets\operatorname{diag}(x_l)$, \quad $X_u\gets\operatorname{diag}(x_u)$
\State $S_l\gets\operatorname{diag}(s_l)$, \quad $S_u\gets\operatorname{diag}(s_u)$
\State $r_p\gets b-Ax$
\State $r_d\gets c-A^T y-s_l+s_u$
\State $r_l\gets \tau_l-X_ls_l$
\State $r_u\gets \tau_u-X_us_u$
\State $\Theta\gets X_l^{-1}S_l+X_u^{-1}S_u$
\State $D^2\gets \Theta^{-1}$, \quad $D\gets (D^2)^{1/2}$
\State $g\gets -r_d+X_l^{-1}r_l-X_u^{-1}r_u$
\State $M_{\mathrm{NES}}\gets AD^2A^T$, \quad $\sigma_{\mathrm{NES}}\gets r_p-AD^2g$
\State Select or update a MaxVol basis $\mathcal{B}$ of $AD$ using \eqref{eq:maxvol-tableau}
\State $A_{\Bhat}\gets A_{[:,\mathcal{B}]}$, \quad $D_{\Bhat}\gets\operatorname{diag}(d_j:j\in\mathcal{B})$
\State $P\gets D_{\Bhat}^{-1}A_{\Bhat}^{-1}$
\State $\widehat M\gets PM_{\mathrm{NES}}P^T$, \quad $\widehat\sigma\gets P\sigma_{\mathrm{NES}}$
\State Compute $z$ by a QLSA with $\|\widehat Mz-\widehat\sigma\|_2\leq\varepsilon_{\mathrm{lin}}$
\State $\widehat r\gets \widehat Mz-\widehat\sigma$
\State $\Delta y\gets P^T z$
\State $h\gets 0$, \quad $h_{\mathcal{B}}\gets D_{\Bhat}\widehat r$
\State $\Delta x^{(0)}\gets D^2(g+A^T\Delta y)$
\State $\Delta s_l\gets X_l^{-1}r_l-X_l^{-1}S_l\Delta x^{(0)}$
\State $\Delta s_u\gets X_u^{-1}r_u+X_u^{-1}S_u\Delta x^{(0)}$
\State $\Delta x\gets\Delta x^{(0)}-h$
\State \Return $(\Delta x,\Delta y,\Delta s_l,\Delta s_u)$
\end{algorithmic}
\end{algorithm}

\section{Neighborhood Preservation and Complexity}
\label{sec:convergence-complexity}

We relate the bounded direction recovery to the inexact-infeasible analysis of \citet{Mohammadisiahroudi2024JOTA}. Assume that $A$ has full row rank, a strictly feasible primal--dual point exists, and classical recovery is performed in exact arithmetic. The IPM iteration uses $\tau_l=\tau_u=\beta_1\mu\mathbf1$ and enforces \eqref{eq:linear-tolerance-budget}, so that $\|\rho_c\|_\infty\leq\eta\mu$. Define the neighborhood
\begin{align*}
\mathcal N_{\infty}(\gamma_{\mathrm{nb}},\gamma_{\mathrm f})
=\big\{(x,y,s_l,s_u):\;&x_l,x_u,s_l,s_u>0,\quad
\begin{pmatrix}X_ls_l\\X_us_u\end{pmatrix}\geq\gamma_{\mathrm{nb}}\mu\mathbf1,\notag\\[-2pt]
&\|(r_p,r_d)\|_2\leq\gamma_{\mathrm f}\mu\big\},
\end{align*}
where $0<\gamma_{\mathrm{nb}}<1$ and $\gamma_{\mathrm f}\geq1$ are fixed. The initial point is chosen in this neighborhood. Choose fixed $0<\eta<\beta_1<\beta_2<1$ such that
\begin{align}
\delta_{\mathrm{nb}}:=\min\{\beta_1-\eta,\;
\beta_2-\beta_1-\eta,\;
(1-\gamma_{\mathrm{nb}})\beta_1-(1+\gamma_{\mathrm{nb}})\eta\}>0.
\label{eq:bounded-neighborhood-parameters}
\end{align}
This condition allows either sign in each component of the complementarity error.

\begin{boundedlemma}[Preservation of the bounded neighborhood]
\label{lem:bounded-neighborhood}
At an iterate in $\mathcal N_{\infty}$, apply Procedure~\ref{proc:bounded-inexact-direction} with the preceding centering and error budget $\varepsilon_{\rm lin}$. Let $q_c=(\Delta x\circ\Delta s_l,-\Delta x\circ\Delta s_u)^T$, $\bar q_c=\mathbf1^Tq_c/(2n)$, and
\begin{align*}
\varphi_k&=\max\big\{|\bar q_c|,\;\|q_c-\gamma_{\mathrm{nb}}\bar q_c\mathbf1\|_\infty\big\},
&\bar\alpha_k&=\min\left\{\frac12,\frac{\delta_{\mathrm{nb}}\mu}{2\varphi_k}\right\}.
\end{align*}
The quotient is interpreted as $+\infty$ when $\varphi_k=0$. Every common step $0<\alpha\leq\bar\alpha_k$ keeps the iterate in $\mathcal N_{\infty}$ and satisfies
\begin{align}
(1-\alpha)\mu\leq\mu(\alpha)
\leq[1-\alpha(1-\beta_2)]\mu.
\label{eq:bounded-gap-contraction}
\end{align}
Consequently, an IPM iteration taking such steps preserves the neighborhood by induction.
\end{boundedlemma}
\begin{proof}
This is the two-bound counterpart of \citet[Lemmas~4.4--4.5 and~4.7]{Mohammadisiahroudi2024JOTA}, using Proposition~\ref{prop:bounded-residual-transfer}. With $\bar\rho_c=\mathbf1^T\rho_c/(2n)$, direct expansion gives
\begin{align*}
\begin{pmatrix}X_l(\alpha)s_l(\alpha)\\X_u(\alpha)s_u(\alpha)\end{pmatrix}&=(1-\alpha)\begin{pmatrix}X_ls_l\\X_us_u\end{pmatrix}+\alpha\beta_1\mu\mathbf1+\alpha\rho_c+\alpha^2q_c,\notag\\
\mu(\alpha)&=(1-\alpha)\mu+\alpha\beta_1\mu+\alpha\bar\rho_c+\alpha^2\bar q_c.
\end{align*}
Since $|\bar\rho_c|\leq\eta\mu$, each component of $\binom{X_l(\alpha)s_l(\alpha)}{X_u(\alpha)s_u(\alpha)}-\gamma_{\mathrm{nb}}\mu(\alpha)\mathbf1$, and both margins in \eqref{eq:bounded-gap-contraction}, is bounded below by $\alpha\delta_{\mathrm{nb}}\mu-\alpha^2\varphi_k\geq\alpha\delta_{\mathrm{nb}}\mu/2$. These inequalities hold along the entire segment. Thus $\mu(\alpha)>0$, and no initially positive slack or multiplier can cross zero because its product remains positive. Finally, \eqref{eq:feasibility-residual-update} and the lower bound on $\mu(\alpha)$ preserve $\|(r_p,r_d)\|_2/\mu\leq\gamma_{\mathrm f}$.
\end{proof}

\begin{boundedlemma}[Iteration complexity, based on Theorem~4.1 in~\cite{Mohammadisiahroudi2024JOTA}]
\label{lem:bounded-iteration-complexity}
Let $\epsilon_{\mathrm{IPM}}>0$. Start the bounded QIPM from an iterate in $\mathcal N_{\infty}(\gamma_{\mathrm{nb}},\gamma_{\mathrm f})$. Suppose that the method uses Procedure~\ref{proc:bounded-inexact-direction}, the error budget \eqref{eq:linear-tolerance-budget}, and fixed parameters satisfying \eqref{eq:bounded-neighborhood-parameters}. Assume that
\begin{align}
\varphi_k\leq C_{\mathrm{dir}}(2n)^2\mu^{(k)}
\qquad\text{at every iteration},
\label{eq:bounded-direction-assumption}
\end{align}
and that the line search preserves $\mathcal N_{\infty}$ and \eqref{eq:bounded-gap-contraction}, with $\alpha_k\geq c_{\mathrm{step}}\bar\alpha_k$. Here $C_{\mathrm{dir}}>0$ and $c_{\mathrm{step}}\in(0,1]$ are independent of dimension and target accuracy. Then the method attains $\mu^{(k)}\leq\epsilon_{\mathrm{IPM}}$ and $\|(r_p^{(k)},r_d^{(k)})\|_2\leq\epsilon_{\mathrm{IPM}}$ within
\begin{align*}
N_{\mathrm{it}}=O(n^2L_{\mathrm{out}}),\qquad
L_{\mathrm{out}}=\log\left(2+\frac{\gamma_{\mathrm f}\mu^{(0)}}{\epsilon_{\mathrm{IPM}}}\right)
\end{align*}
iterations.
\end{boundedlemma}
\begin{proof}
Apply the contraction argument in the proof of \citet[Theorem~4.1]{Mohammadisiahroudi2024JOTA}, using Lemma~\ref{lem:bounded-neighborhood} and \eqref{eq:bounded-direction-assumption} for the $2n$ bound-complementarity pairs.
\end{proof}

For the solver bound, let $E\in\mathbb R^{m\times n}$ be the scaled tableau in \eqref{eq:maxvol-tableau}, with the basis columns ordered first. Then $\widehat M=EE^T$; its rectangular encoding is developed in Section~\ref{subsubsec:rectangular-factor}.

\begin{boundedlemma}[Per-iteration complexity, based on Theorem~3.3 in~\cite{mohammadisiahroudi2025improvements}]
\label{lem:bounded-per-iteration-complexity}
At iteration $k$, let $E^{(k)}\in\mathbb R^{m\times n}$ have rank $m$ and $\widehat M^{(k)}=E^{(k)}(E^{(k)})^T$. Assume that, for the current basis, the factor and right-hand side can be formed in $O(mn)$ classical operations. Assume quantum random-access memory (QRAM) access supporting efficient row-state and row-norm-state preparation for $E^{(k)}$, the required right-hand-side state preparation, and controlled calls to these input oracles and their inverses. For any prescribed tolerance
\begin{align*}
0<\varepsilon_{\mathrm{lin}}^{(k)}\leq\frac{\eta\mu^{(k)}}{\Lambda_c^{(k)}},
\end{align*}
a block-encoding-based quantum linear solver with certified tomography and iterative refinement can compute a classical vector $z^{(k)}$ satisfying
\begin{align*}
\|\widehat M^{(k)}z^{(k)}-\widehat\sigma^{(k)}\|_2\leq\varepsilon_{\mathrm{lin}}^{(k)}
\end{align*}
with quantum query and classical arithmetic costs
\begin{align*}
Q_k&=\widetilde O\!\left(m\kappa(E^{(k)})^2\|E^{(k)}\|_F\right),
&C_k&=\widetilde O(mn),
\end{align*}
respectively. Here $\kappa(E^{(k)})$ is the ratio of its largest and smallest nonzero singular values. The suppressed factors are polylogarithmic in the dimensions, condition number, and $2+\|\widehat\sigma^{(k)}\|_2/\varepsilon_{\mathrm{lin}}^{(k)}$. These costs include refinement and classical readout, but exclude one-time preprocessing and basis changes.
\end{boundedlemma}
\begin{proof}
Use the refined linear-solver complexity bound in \citet[Theorem~3.3]{mohammadisiahroudi2025improvements}, with $\varepsilon_{\mathrm{lin}}^{(k)}$ as the absolute residual tolerance. Equation~\eqref{eq:linear-tolerance-budget} supplies the required bound on the transferred complementarity error.
\end{proof}

Power-of-two padding has size $N_E<2n$ for $m\leq n$ and preserves the nonzero singular values. Fixed-basis canonicalization costs $O(m^2n)$ once; per-iteration classical work includes forming and loading the factor and right-hand side, factor-based residual evaluation, and direction recovery. MaxVol updates and basis reconstruction are counted separately.

\begin{boundedcorollary}[Conditional total complexity]
\label{cor:bounded-total-complexity}
Under the assumptions of Lemmas~\ref{lem:bounded-iteration-complexity} and~\ref{lem:bounded-per-iteration-complexity}, set $\mathcal K_E=\max_{k<N_{\mathrm{it}}}\kappa(E^{(k)})$ and $\Phi_E=\max_{k<N_{\mathrm{it}}}\|E^{(k)}\|_F$. Multiplying the bounds in Lemmas~\ref{lem:bounded-iteration-complexity} and~\ref{lem:bounded-per-iteration-complexity} gives
\begin{align*}
Q_{\mathrm{total}}&=\widetilde O\!\left(mn^2\mathcal K_E^2\Phi_E L_{\mathrm{out}}\right),\notag\\
C_{\mathrm{total}}&=C_{\mathrm{pre}}+\widetilde O\!\left(mn^3L_{\mathrm{out}}\right)
+\sum_{k<N_{\mathrm{it}}}\big(C_{\mathrm{MV},k}+C_{\mathrm{search},k}\big),
\end{align*}
where $C_{\mathrm{pre}}$ denotes one-time preprocessing, and the last two terms account for basis maintenance and the line search. Quantum costs count oracle queries; classical costs count arithmetic operations.
\end{boundedcorollary}
These bounds condition on successful certified solves; $\mathcal K_E$ and $\Phi_E$ may depend on accuracy. Gate, polynomial-degree, and shot costs for the HHL, dense, Pauli, and rectangular-QSVT realizations, as well as offline simulation and validation, require separate accounting. Success-based readout must meet the certified solver assumptions; exact simulator amplitudes do not establish them. Omitting refinement retains the conclusions only if the same residual budget is met.

\section{Quantum Linear System Solvers for the Bounded MNES}
\label{sec:qlsa-development}

The B-MNES derived in Section~\ref{sec:QIPM4BLO} provides a common linear-algebra problem for the quantum part of the method. In a fixed interior point iteration, the solution required satisfies $\widehat Mz=\widehat\sigma$ up to a certain error. We consider two approaches: the Harrow-Hassidim-Lloyd (HHL) algorithm and Quantum Singular Value Transformation (QSVT). The former implements inversion through eigenvalue estimation and controlled rotations, whereas the latter uses a polynomial transformation of a block-encoded matrix. Their application to the B-MNES therefore requires different constructions, even though both ultimately provide information about the same solution vector $z$.

Throughout this section, $Mz=\sigma$ denotes a generic real symmetric positive-definite system, with $M=\widehat M$ and $\sigma=\widehat\sigma$ in the bounded formulation presented in Section~\ref{sec:QIPM4BLO}. We introduce the basics of the HHL and QSVT algorithms in Sections~\ref{subsec:hhl-development} and~\ref{subsec:qsvt-development}, respectively, and present the modifications we applied to these algorithms. The output of each QLSA upon computational-basis measurements reveals only squared magnitudes and does not represent the sign and norm scaling of the classical solution. Quantum tomography is the standard procedure for restoring the norm and sign of the classical solution. We present our tomography procedure in Section~\ref{subsec:tomography}. 

\subsection{The HHL Algorithm}
\label{subsec:hhl-development}

The HHL algorithm prepares a state proportional to $M^{-1}\sigma$ by applying an approximate reciprocal to the eigenvalues of $M$~\cite{Harrow2009}. Let $M e_j=\lambda_j e_j$ and write the normalized right-hand-side state as $\ket \sigma=\sum_j\beta_j\ket{e_j}$. Quantum phase estimation applied to $e^{iMt_{\rm evol}}$ associates an eigenvalue estimate with each component:
\begin{align*}
\ket \sigma\ket 0
\longmapsto
\sum_j\beta_j\ket{e_j}\ket{\widetilde\lambda_j}.
\end{align*}
A controlled rotation then assigns success-ancilla amplitude $C_M/\widetilde\lambda_j$, where $C_M$ keeps the rotation amplitudes within the unit interval. After reversing phase estimation and conditioning on success, the ideal output is
\begin{align*}
\ket{z}
=\frac{\sum_j\beta_j\lambda_j^{-1}\ket{e_j}}
{\left\|\sum_j\beta_j\lambda_j^{-1}e_j\right\|_2}
=\frac{M^{-1}\sigma}{\|M^{-1}\sigma\|_2}.
\end{align*}
Finite phase resolution, approximate Hamiltonian evolution, and readout introduce distinct errors. The positive definiteness of the B-MNES permits this construction directly, without a Hermitian embedding of a non-Hermitian system. Its use within our QIPM required a realizable Hamiltonian simulation, a reciprocal rotation, and a signed classical direction. We develop these components below.

\subsubsection{Hamiltonian Simulation by Pauli Decomposition and Trotterization}
\label{subsubsec:hhl-trotter}

Phase estimation requires controlled applications of $e^{iMt_{\rm evol}}$ at several evolution times. We express the padded real symmetric matrix in a Pauli basis,
\begin{align}
M=\sum_{j=1}^{L_M}\omega_jP_j,
\qquad \omega_j\in\mathbb R,
\label{eq:hhl-pauli-decomposition}
\end{align}
where $L_M$ is the number of Pauli terms in the Pauli decomposition of $M$ and each $P_j$ is a tensor product of Pauli operators. This representation reduces Hamiltonian simulation to exponentials of individual Pauli strings. The HHL decomposition retains the identity contribution and every nonzero coefficient.

The Pauli terms generally do not commute. We therefore approximate the evolution by a symmetric second-order product formula, a technique known as Trotter-Suzuki decomposition. With $K$ trotter steps and $\Delta t=t_{\rm evol}/K$, the approximation is
\begin{align*}
e^{iMt_{\rm evol}}\approx
\left[
\left(\prod_{j=1}^{L_M}e^{i\omega_jP_j\Delta t/2}\right)
\left(\prod_{j=L_M}^{1}e^{i\omega_jP_j\Delta t/2}\right)
\right]^K.
\end{align*}
The reverse ordering makes the composition symmetric. For fixed $M$ and $t_{\rm evol}$, increasing $K$ reduces the product-formula error; the associated constants depend on commutators of the Pauli terms. If the terms commute, their product is exact. This construction avoids treating a dense matrix exponential as an elementary quantum operation, while making the dependence on the number of retained terms explicit.

The evolution time also determines the spectral interval represented by phase estimation. It must distinguish the relevant eigenvalues without phase ambiguity. In our construction, the spectral scale is obtained classically, and the same Trotter step count is used for the different controlled evolution times. Consequently, accuracy at the longest evolution time must be considered separately from the number of phase-estimation qubits. A larger phase register alone cannot remove Hamiltonian-simulation error. Pauli-exponential calls are also not elementary-gate counts; the length of each string and the decomposition of its controls contribute to the circuit cost.

\subsubsection{Reciprocal Eigenvalue Rotation using UCRY}
\label{subsubsec:hhl-ucry}

Once the eigenvalue information is stored in the phase register, inversion requires a rotation whose angle depends on that register. Let $p$ be its width and let $\widetilde\lambda_k$ be the eigenvalue represented by basis state $\ket k$. We realize the reciprocal step as a uniformly controlled $R_y$ rotation (UCRY):
\begin{align*}
U_{\mathrm{inv}}
&=\sum_{k=0}^{2^p-1}\ket k\bra k\otimes R_y(\theta_k),\notag\\
\theta_k
&=2\arcsin\!\left(\operatorname{clip}
\left(\frac{C_M}{\widetilde\lambda_k},-1,1\right)\right),
\qquad \widetilde\lambda_k\neq0.
\end{align*}
The zero-eigenvalue grid point is assigned zero rotation. Ideally, a represented eigenvalue produces
\begin{align*}
\ket k\ket0
\longmapsto
\ket k\left(
\sqrt{1-C_M^2/\widetilde\lambda_k^2}\ket0
+\frac{C_M}{\widetilde\lambda_k}\ket1
\right),
\end{align*}
when clipping is inactive.

UCRY provides a systematic realization of the angle dependence across the full phase register. In particular, the inversion step is determined by the estimated eigenvalue rather than by a special form of the input matrix. The uniformly controlled rotation is decomposed into rotations and CNOT gates, replacing an abstract reciprocal oracle with an explicit circuit construction. The angle table nevertheless contains $2^p$ entries, so this realization does not provide a precision-independent arithmetic inverse. Clipping prevents invalid rotations but can distort the intended reciprocal near poorly resolved eigenvalues. The rotation scale, spectral representation, and Hamiltonian-simulation accuracy must therefore be considered together.

\subsection{Quantum Singular Value Transformation}
\label{subsec:qsvt-development}

QSVT applies a polynomial to the singular values of a matrix represented within a unitary operator~\cite{Gilyen2019}. This representation is called a \emph{block encoding}. For a square matrix $M$, a unitary $U_M$ with $a$ auxiliary qubits is an $(\alpha_M,a,\epsilon_{\mathrm{BE}})$ block encoding if
\begin{align*}
\left\|M-\alpha_M
(\bra{0^a}\otimes I)U_M(\ket{0^a}\otimes I)\right\|_2
\leq\epsilon_{\mathrm{BE}}.
\end{align*}
Thus the selected block represents $M/\alpha_M$, with normalization $\alpha_M$ and encoding error $\epsilon_{\mathrm{BE}}$.

QSVT combines this encoding, its adjoint, and phase rotations to implement an admissible singular-value polynomial. For positive-definite $M$, an inverse polynomial on the normalized spectral interval gives
\begin{align*}
p_\ell(x)\approx\frac{s_{\mathrm{pol}}}{x}
\quad(x\in[\delta,1]),
\qquad
p_\ell(M/\alpha_M)\sigma\approx s_{\mathrm{pol}}\alpha_M M^{-1}\sigma.
\end{align*}
The polynomial must satisfy the parity and boundedness conditions required by QSVT. Its degree $\ell$, the gap $\delta$, and the cost of the encoding govern the resources needed. Here, $s_{\mathrm{pol}} > 0$ is the scaling factor for the inverse-approximating polynomial. For the B-MNES, the main development is therefore the choice of the encoded matrix. We consider square encodings of $\widehat M$ and a rectangular encoding that uses its factor structure.

\subsubsection{Dense and Pauli Block Encodings of the B-MNES}
\label{subsubsec:square-encodings}

A direct construction starts from the square positive-definite B-MNES. After identity padding, let $M$ denote the resulting matrix and set $H_M=M/\alpha_M$, with $\alpha_M\geq\|M\|_2$. The dense dilation is
\begin{align*}
U_M=
\begin{pmatrix}
H_M&\sqrt{I-H_M^2}\\
\sqrt{I-H_M^2}&-H_M
\end{pmatrix}.
\end{align*}
Since $H_M$ commutes with its matrix functions, direct multiplication gives $U_M^2=I$. Its leading block is $M/\alpha_M$. This construction gives a useful reference for the polynomial transformation, but it requires a dense spectral decomposition and matrix-square-root construction. A compact block representation alone does not make the associated arbitrary unitary inexpensive to implement. We use this dense block encoding as a base for comparison in our results, ignoring the cost of block encoding. 

An alternative uses a Pauli expansion $M=\sum_{j=1}^{L_Q}\omega_jP_j$. Unlike \eqref{eq:hhl-pauli-decomposition}, this expansion is used to construct a linear combination of unitaries (LCUs) rather than a Hamiltonian product formula. Define
\begin{align*}
\alpha_M&=\sum_{j=1}^{L_Q}|\omega_j|,
&\ket\chi&=\sum_{j=1}^{L_Q}\sqrt{|\omega_j|/\alpha_M}\ket j,\notag\\
\mathrm{SELECT}
&=\sum_{j=1}^{L_Q}\ket j\bra j\otimes\operatorname{sgn}(\omega_j)P_j.
\end{align*}
Preparing $\ket\chi$, applying SELECT, and reversing the preparation yields a block encoding of $M/\alpha_M$. Coefficient signs are included in SELECT, while their absolute values determine the preparation amplitudes.

We distinguish a full Pauli expansion from an approximation obtained by discarding coefficients under a global error budget. If $M_J$ retains the terms indexed by $J$, orthogonality of Pauli strings gives the derived identity
\begin{align*}
\|M-M_J\|_F^2=N_M\sum_{j\notin J}|\omega_j|^2,
\end{align*}
where $N_M$ is the padded matrix dimension. The identity term is retained. Controlling both absolute and relative Frobenius error bounds the operator error, but does not guarantee a substantial reduction in either term count or normalization. In particular, the inverse interval must account for the perturbation of the smallest eigenvalue. Residual refinement is performed against the original B-MNES, not the truncated matrix.

Both square constructions still require formation of $\widehat M$. The dense dilation additionally requires matrix functions, while the Pauli construction introduces a selector register and a term-dependent normalization. These considerations motivate an encoding that acts directly on a rectangular factor.

\subsubsection{A Rectangular Factor of the B-MNES}
\label{subsubsec:rectangular-factor}

In this section, we present an idea that helps with the block encoding matrix $M$, which is directly inspired by the idea presented in~\cite{mohammadisiahroudi2025improvements}. Let $\mathcal{N}$ be the complement of the ordered basis $\mathcal B$, and introduce canonical equality coordinates
\begin{align*}
\bar A=A_{\Bhat}^{-1}A,\qquad
\bar r_p=A_{\Bhat}^{-1}r_p.
\end{align*}
Then $\bar A_{[:,\mathcal B]}=I_m$. With the columns ordered as $[\mathcal B,\mathcal{N}]$, the scaled tableau has the factorization
\begin{align*}
E&=[I_m\ \ F],
&F&=D_{\Bhat}^{-1}\bar A_{[:,\mathcal{N}]}D_{\mathcal{N}},\notag\\
\widehat M&=EE^T=I_m+FF^T.
\end{align*}
Here $D_{\mathcal{N}}$ contains the non-basis diagonal entries of $D$. The following derivation expresses the B-MNES right-hand side in the same factor coordinates:
\begin{align}
t&=\begin{pmatrix}
D_{\Bhat}^{-1}\bar r_p-D_{\Bhat}g_{\mathcal B}\\
-D_{\mathcal{N}}g_{\mathcal{N}}
\end{pmatrix},
&\widehat\sigma&=Et.
\label{eq:rectangular-factor-rhs}
\end{align}
Consequently, the required reduced vector is
\begin{align*}
z=(EE^T)^{-1}Et.
\end{align*}

To identify the appropriate singular-value transformation, write the thin singular value decomposition $E=U\Gamma V^T$, where $\Gamma=\operatorname{diag}(\gamma_1,\ldots,\gamma_m)$ contains the positive singular values of $E$. This decomposition is used only for the derivation. Since the identity block gives $E$ full row rank,
\begin{align}
(EE^T)^{-1}E
=U\Gamma^{-1}V^T
=(E^\dagger)^T.
\label{eq:rectangular-inverse-orientation}
\end{align}
Thus the desired map takes an $n$-dimensional input $t$ to the $m$-dimensional reduced solution $z$. It is the transpose of the usual pseudoinverse $E^\dagger$, whose domain and range are reversed. An odd inverse singular-value transformation of $E$ has precisely the required orientation.

For a residual $r^{(j)}=\widehat Mz^{(j)}-\widehat\sigma\in\mathbb R^m$ in iterative refinement, the correction right-hand side is $-r^{(j)}$. The identity block of $E$ supplies the input
\begin{align*}
t_r^{(j)}&=\begin{pmatrix}-r^{(j)}\\0_{n-m}\end{pmatrix},
&Et_r^{(j)}&=-r^{(j)},\notag\\
(E^\dagger)^Tt_r^{(j)}&=-\widehat M^{-1}r^{(j)}.
\end{align*}
Thus subsequent corrections use this lifted residual, whereas the original right-hand side may use $t$ from \eqref{eq:rectangular-factor-rhs}. No classical linear system solve is required for the lift. Its input norm is $\|t_r^{(j)}\|_2=\|r^{(j)}\|_2$, and the corresponding readout gain uses this norm.

This factor representation has two advantages. First, it avoids forming the Gram matrix: its action can be evaluated as
\begin{align*}
\widehat Mv=v+F(F^Tv),
\end{align*}
using matrix-vector products. Second, the relation between the singular values of $E$ and the eigenvalues of $EE^T$ gives
\begin{align}
\gamma_{\min}(E)\geq1,
\qquad
\kappa(E)=\sqrt{\kappa(\widehat M)}.
\label{eq:rectangular-condition-relation}
\end{align}
Here 
\begin{align*}
    \kappa(E) \coloneqq \|E\|_2 \|E^\dagger\|_2 = \frac{\gamma_{\max}(E)}{\gamma_{\min}(E)},
\end{align*}
and $\gamma_{\max}(E)$ and $\gamma_{\min}(E)$ denote the largest and smallest of these positive singular values, respectively. The inverse polynomial therefore acts on singular values before they are squared in the normal equations. The benefit must still be assessed together with the block-encoding normalization; \eqref{eq:rectangular-condition-relation} alone does not imply a corresponding reduction in total quantum cost.

\paragraph{Block encoding from the rows of the factor.}
\label{factor-block-encoding}
The factor can be encoded using normalized rows and their norms. Pad $E$ with zeros to a square dimension $N_E$ large enough for both $m$ and $n$, i.e.,
\begin{align*}
    N_E = 2^{\lceil \log_2 \max(m,n) \rceil},
\end{align*}
and define
\begin{align}
\varrho_i=\|E_{i,:}\|_2,\qquad
\alpha_E=\|E\|_F=\sqrt{\sum_i \varrho_i^2}.
\label{eq:factor-row-normalization}
\end{align}
Consider a row-norm preparation $\mathcal{U_{\rm norm}}$ and a controlled row preparation $\mathcal{U_{\rm row}}$ satisfying
\begin{align*}
\mathcal{U_{\rm norm}}\ket0\ket j
&=\sum_i\frac{\varrho_i}{\alpha_E}\ket i\ket j,\notag\\
\mathcal{U_{\rm row}}\ket0\ket i
&=\sum_j\frac{E_{ij}}{\varrho_i}\ket j\ket i,
\qquad \varrho_i\neq0.
\end{align*}
Rows of zero norm can be assigned arbitrary normalized states because their row-norm amplitudes vanish. Applying $\mathcal{U_{\rm norm}}$, exchanging the registers, and applying $\mathcal{U_{\rm row}}^\dagger$ produces
\begin{align*}
U_E&=\mathcal{U_{\rm row}}^\dagger\,\mathrm{SWAP}\,\mathcal{U_{\rm norm}},\notag\\
(\bra0\otimes I)U_E(\ket0\otimes I)
&=E_{\mathrm{pad}}/\alpha_E.
\end{align*}
This equality follows by taking the overlap of a column basis state with the prepared normalized row. Signed real row entries are preserved by controlled rotations. No factorization of $E$ or square root of $EE^T$ is required.

Unlike the symmetric dense dilation, $U_E$ need not be Hermitian. The rectangular QSVT sequence must therefore alternate the encoding with its true adjoint. Merely changing the placement of a reflection is insufficient. The adjoint reverses the preparation operations and their rotation angles, ensuring that the sequence transforms the singular values in \eqref{eq:rectangular-inverse-orientation}.

The normalization in \eqref{eq:factor-row-normalization} is explicit and inexpensive to evaluate relative to a spectral factorization, but it introduces its own dimensional dependence:
\begin{align*}
\alpha_E^2=m+\|F\|_F^2.
\end{align*}
The guaranteed normalized nonzero singular-value gap is therefore $1/\alpha_E$ for an exact encoding. For an operator perturbation of the active $m\times n$ factor bounded by $\epsilon_E<1$, its $m$ nonzero singular values retain the lower bound $(1-\epsilon_E)/\alpha_E$ after normalization. This bound does not cover perturbations that introduce additional nonzero singular values in the padded null space. Such a spectral adjustment is not, by itself, an end-to-end error bound for the full circuit. Moreover, even $F=0$ gives $\alpha_E=\sqrt m$. The row construction consequently avoids particular dense matrix operations without making its normalization or input preparation independent of problem size. Padding depends on $\max(m,n)$, and explicit preparation still requires access to the matrix entries and the input vector.

\subsubsection{Inverse-polynomial Construction and Phase Realization}
\label{subsubsec:qsvt-polynomial}

We use an odd Chebyshev approximation motivated by polynomial representations of the inverse~\cite{ChildsKothariSomma2017}. For a positive integer $b_{\mathrm{pol}}$, the polynomial
\begin{align*}
q_{b_{\mathrm{pol}}}(x)
=\frac{1-(1-x^2)^{b_{\mathrm{pol}}}}{x}
\end{align*}
is defined continuously at zero, where its value is zero. Its relative inverse error satisfies the derived identity and bound
\begin{align*}
|1-xq_{b_{\mathrm{pol}}}(x)|
=(1-x^2)^{b_{\mathrm{pol}}}
\leq e^{-b_{\mathrm{pol}}\delta^2},
\qquad \delta\leq|x|\leq1.
\end{align*}
This separates approximation on the nonzero singular-value interval from behavior at zero.

Rather than retain the full degree, we truncate its odd Chebyshev expansion and use the scale $s_{\mathrm{pol}}>0$:
\begin{align*}
p_\ell(x)
=s_{\mathrm{pol}}\sum_{j=0}^{k-1}\zeta_jT_{2j+1}(x),
\qquad \ell=2k-1,\notag\\
\zeta_j=4(-1)^j\Pr\!\left[
\operatorname{Bin}(2b_{\mathrm{pol}},1/2)>b_{\mathrm{pol}}+j
\right].
\end{align*}
The truncation is selected from a bound on the omitted relative-inverse tail, while the scaling controls the polynomial on the whole interval $[-1,1]$. Reducing the degree shortens the transformation, but scaling also changes the useful output amplitude. Polynomial accuracy and output success amplitude therefore have different roles.

A classical calculation converts the polynomial coefficients into the rotation angles required by the quantum circuit. These angles define the quantum signal processing (QSP) sequence used in QSVT. The readout isolates the real inverse-polynomial component in a designated success branch, accounting for the known phase associated with the circuit convention. Conditioned on success, computational-basis measurements provide estimates of the normalized component magnitudes.

For the rectangular factor $E$, the polynomial transformation produces a vector approximately proportional to the required reduced solution:
\begin{align*}
U p_\ell(\Gamma/\alpha_E)V^T\frac{t}{\|t\|_2}
\approx\frac{s_{\mathrm{pol}}\alpha_E}{\|t\|_2}z.
\end{align*}
Thus, the transformation recovers the direction of $z$, while its magnitude is determined separately by the scalar fit described in the next section.

Since the polynomial is odd, $p_\ell(0)=0$. Components of the input that are mapped to zero by $E$, including those associated with zero padding, therefore make no contribution to the solution. However, a large component in this nullspace increases the input norm $\|t\|_2$ without contributing to $z$. This reduces the useful output amplitude, even when the nonzero singular values of $E$ are well-conditioned.

\subsection{Recovery of Norm and Signs from Sampled Magnitudes}
\label{subsec:tomography}

The classical Newton step requires signed vector entries, whereas computational-basis measurements determine only squared magnitudes. Quantum tomography algorithms are necessary to retrieve the classical solution after the quantum solve. Quantum simulators allow us to retrieve the classical solutions directly. While we use simulators to obtain these results, we also present our heuristic tomography procedure, which applies to the success-based readout of both HHL and QSVT for each quantum solve call.

If $N_{\rm succ}$ successful ancilla outcomes contain $n_i$ occurrences of index $i$, the conditional estimate is $a_i=\sqrt{n_i/N_{\rm succ}}$. These samples do not determine the relative signs of a real solution. We address this ambiguity by comparing two linear systems related by a positive shift.

For each quantum call to solve a system $Mz=\sigma$, choose $\epsilon_{\mathrm{sh}}>0$ such that
\begin{align*}
    \|M\epsilon_{\mathrm{sh}}\mathbf1\|\leq \frac{1}{2},
\end{align*}
and define
\begin{align*}
\sigma_\epsilon=\sigma+M(\epsilon_{\mathrm{sh}}\mathbf1),
\qquad
M^{-1}\sigma_\epsilon=z+\epsilon_{\mathrm{sh}}\mathbf1.
\end{align*}
The shift is reduced relative to the right-hand-side scale, subject to a positive lower bound. Away from zero, the change from $|z_i|$ to $|z_i+\epsilon_{\mathrm{sh}}|$ provides information about the sign of $z_i$.  Each quantum output is divided by its own solution norm. We therefore estimate and restore these norms before comparing component magnitudes to infer their signs.

Let $G_0,G_\epsilon>0$ denote the known amplitude gains of the unshifted and shifted success branches. Their ideal unnormalized solution components are $G_0z$ and $G_\epsilon(z+\epsilon_{\mathrm{sh}}\mathbf1)$, respectively, so
\begin{align*}
p_0&\approx G_0^2\|z\|_2^2,
&p_\epsilon&\approx G_\epsilon^2\|z+\epsilon_{\mathrm{sh}}\mathbf1\|_2^2.
\end{align*}
For HHL, the common scalings $(M/\|\sigma\|_2,\sigma/\|\sigma\|_2)$ and $(M/\|\sigma_\epsilon\|_2,\sigma_\epsilon/\|\sigma_\epsilon\|_2)$ give $G_0=C_{M,0}$ and $G_\epsilon=C_{M,\epsilon}$, where these are the respective values of the reciprocal-rotation constant $C_M$. For square QSVT encoding the unscaled matrix $M$, the inverse-polynomial component has gain $G_0=s_{\mathrm{pol}}\alpha_M/\|\sigma\|_2$; for the rectangular factor, it has gain $G_0=s_{\mathrm{pol}}\alpha_E/\|t\|_2$. The shifted solve uses its own input norm and circuit scales. Any additional known amplitude scaling of the designated real-component success branch is included in the corresponding gain. With sampled success rates $\widehat p_0$ and $\widehat p_\epsilon$, the comparison magnitudes are
\begin{align}
m_i=\frac{\sqrt{\widehat p_0}}{G_0}|a_i|,
\qquad
m_{\epsilon,i}=\frac{\sqrt{\widehat p_\epsilon}}{G_\epsilon}|a_{\epsilon,i}|.
\label{eq:hhl-comparison-norms}
\end{align}
The input normalization is already included in each gain; approximation and sampling errors can perturb these norm estimates. For a positive comparison margin $\delta_{\mathrm{sh}}$, the recovered signed vector is
\begin{align*}
w_i=
\begin{cases}
0,&m_i<\epsilon_{\mathrm{sh}}\ \text{and}\ m_{\epsilon,i}<\epsilon_{\mathrm{sh}},\\
|a_i|,&m_{\epsilon,i}>m_i+\delta_{\mathrm{sh}},\\
-|a_i|,&m_{\epsilon,i}<m_i-\delta_{\mathrm{sh}}.
\end{cases}
\end{align*}
The norms in \eqref{eq:hhl-comparison-norms} serve the sign comparison; the magnitude of the final correction is obtained as follows.

Once the sign is recovered, the magnitude of a nonzero reconstructed real direction is determined by a scalar least-squares fit to the correction right-hand side $r^{(j)}$:
\begin{align}
\nu_j=\frac{(M\zhat^{(j)})^Tr^{(j)}}{\|M\zhat^{(j)}\|_2^2},
\qquad z^{(j+1)}=z^{(j)}+\nu_j\zhat^{(j)},
\label{eq:ir-scalar-update}
\end{align}
where $\zhat^{(j)}=w^{(j)}$ is the signed vector reconstructed at refinement iteration $j$, which need not have unit norm after thresholding, and $r^{(j)}$ is defined in \eqref{eq:ir-residual}. The actual correction is $\nu_j\zhat^{(j)}$. A negative $\nu_j$ can reverse a global sign, but scalar fitting does not correct arbitrary component-wise sign errors. The residual is then recomputed against the original system matrix. This fit recovers the correction scale without a classical linear system solve and cannot increase the residual norm in exact arithmetic. Geometric convergence nevertheless requires a uniform correction-quality bound such as \eqref{eq:ir-inner-accuracy}; the scalar fit alone does not establish it. Finite-precision residual evaluation also limits the attainable accuracy.

\section{Iterative Refinement for High-precision Quantum Linear System Solves}
\label{sec:iterative-refinement}

The accuracy required by an interior point method changes as the iterates approach a solution of
certain precision. Obtaining this accuracy in a single quantum solve can require finer phase resolution
in HHL or a higher-degree inverse polynomial in QSVT, resulting in a very costly computation.
Iterative refinement provides an alternative: use an approximate quantum solve to construct a
correction, update the classical approximation, and form a new residual. The quantum subroutine
then acts on the remaining error rather than repeatedly solving the original problem to its final
accuracy.

Following the framework of \citet[Section~4]{harkness2026analysis}, recall the system $Mz=\sigma$. Starting from $z^{(0)}=0$, we compute the residual classically:
\begin{align}
r^{(j)}=\sigma-Mz^{(j)}.
\label{eq:ir-residual}
\end{align}
For a nonzero residual, the quantum subroutine approximately solves the correction system with normalized right-hand side $r^{(j)}/\|r^{(j)}\|_2$. After the sign reconstruction and scalar fit in \eqref{eq:ir-scalar-update}, define $\delta z^{(j)}:=\nu_j\zhat^{(j)}/\|r^{(j)}\|_2$. Suppose this reconstructed classical correction satisfies
\begin{align}
\left\|\frac{r^{(j)}}{\|r^{(j)}\|_2}-M\delta z^{(j)}\right\|_2
\leq\epsilon_q,\qquad 0<\epsilon_q<1.
\label{eq:ir-inner-accuracy}
\end{align}
Here $\epsilon_q$ bounds the residual error of the reconstructed and calibrated classical correction, including quantum approximation, readout, sign recovery, and scale fitting. Equivalently, $\|r^{(j)}-\nu_jM\zhat^{(j)}\|_2\leq\epsilon_q\|r^{(j)}\|_2$, which can be verified by classical residual evaluation. The contraction below assumes this bound with a fixed $\epsilon_q<1$, independent of the desired final precision; quantum-state accuracy alone does not establish it. The correction is rescaled by the residual norm and added to the current approximation:
\begin{align*}
z^{(j+1)}=z^{(j)}+\|r^{(j)}\|_2\delta z^{(j)}.
\end{align*}
Substitution into the residual definition gives
\begin{align*}
\|r^{(j+1)}\|_2
&=\|r^{(j)}\|_2
\left\|\frac{r^{(j)}}{\|r^{(j)}\|_2}-M\delta z^{(j)}\right\|_2
\leq\epsilon_q\|r^{(j)}\|_2,
\end{align*}
and hence $\|r^{(j)}\|_2\leq\epsilon_q^j\|\sigma\|_2$. Thus, for fixed $\epsilon_q$, reducing the residual to $\epsilon<\|\sigma\|_2$ requires at most $\lceil\log(\|\sigma\|_2/\epsilon)/\log(1/\epsilon_q)\rceil$ corrections in exact arithmetic. High final accuracy is therefore obtained through repeated low-precision solves. Classical residual evaluation, state preparation, and correction readout remain necessary at each step. Solution accuracy also depends on conditioning, since $\|z^{(j)}-M^{-1}\sigma\|_2\leq\|M^{-1}\|_2\|r^{(j)}\|_2$.

For $M=\widehat M$ and $\sigma=\widehat\sigma$, the final refinement residual is precisely $\widehat r=r^{(j_\star)}$ in Procedure~\ref{proc:bounded-inexact-direction}, where $j_\star$ is the final refinement index. The final absolute tolerance $\epsilon$ is therefore $\varepsilon_{\mathrm{lin}}$. In the implementation, this target is selected adaptively using the current IPM normalized complementarity gap $\mu$. This permits looser solves during the early iterations and tighter solves as the complementarity measure decreases. For the complementarity budget in \eqref{eq:linear-tolerance-budget}, an absolute stopping test uses $\|r^{(j)}\|_2\leq\varepsilon_{\mathrm{lin}}\leq\eta\mu/\Lambda_c$. If the stopping test is relative, $\|r^{(j)}\|_2\leq\epsilon_{\mathrm{IR}}\|\widehat\sigma\|_2$, then, for $\widehat\sigma\ne0$, the sufficient target is $\epsilon_{\mathrm{IR}}\leq\eta\mu/(\Lambda_c\|\widehat\sigma\|_2)$. A baseline tolerance can tighten this target but cannot relax the prescribed budget. This adaptive target is distinct from the fixed inner accuracy $\epsilon_q$ used in the analysis above: $\epsilon_q$ controls the quality of each correction, whereas the IR target determines the final accuracy required from the accumulated solution at the current IPM iteration.

\section{Results}\label{sec:Results}

\subsection{Experimental setup and evaluation measures}
\label{subsec:results-setup}

We compare four realizations of the bounded QIPM: HHL with sampled readout, HHL with direct-state extraction, dense QSVT with direct-state extraction, and rectangular-factor QSVT with direct-state extraction. For experiments, we solve FBA problems on three metabolic networks, introduced in~\cite{JoshiKoyama2026}. The mapping of problems is handled simply with $f_{\mathrm{bio}}(v)=-c^Tx$, where $f_{\mathrm{bio}}(v)$ is the biological objective, taken here to be biomass. Further, the coefficient matrix $A$ in our derivation is equivalent to the stoichiometric matrix. The identifiers C, N, and L denote the three metabolic networks: the carbon core, the \emph{E.\ coli} core without currency metabolites, and the larger \emph{E.\ coli} core, respectively. 
C is the central carbon network of \cite{JoshiKoyama2026}, and L is the standard \textit{E. coli} core model \cite{orth2010ecoli} taken from the BiGG database \cite{king2016bigg}. N is obtained from L by removing currency metabolites, which are ubiquitous cofactors such as ATP, NAD(P)H, H$_2$O and phosphate that transport energy and redox equivalents between reactions. Table~\ref{tab:fba-matrix-dimensions} gives the dimensions of the three metabolic-network instances.
Suffixes 1, 2, 3, and 4 identify the four realizations in the order listed above. 

\begin{table}[!htbp]
\centering
\caption{Problem dimensions and padded quantum inputs. Square-system padding appends an identity block; rectangular-factor padding appends zeros.}
\label{tab:fba-matrix-dimensions}
\small
\begin{tabular}{lcccc}
\toprule
Instance & Original matrix & Reduced matrix / $E$ & Padded $\widehat M$ & Padded $E$\\
\midrule
C: Carbon core & $20\times22$ & $20\times22$ & $32\times32$ & $32\times32$\\
N: \emph{E.\ coli}-no currency & $53\times81$ & $52\times81$ & $64\times64$ & $128\times128$\\
L: \emph{E.\ coli} core & $72\times95$ & $67\times95$ & $128\times128$ & $128\times128$\\
\bottomrule
\end{tabular}
\end{table}

Before running the QIPM, for each dataset, dependent equality rows are removed by pivoted QR to remove rank deficiency, followed by thin-SVD row whitening and canonical-tableau construction in order to precondition the problem matrix. The whitening uses SVD coordinates rather than the symmetric inverse-square-root coordinates discussed earlier. Thus, primal flux coordinates are unchanged. These operations are executed only once. All runs start from the initial point configuration $x=(l+u)/2$, $y=0$, $s_l=X_l^{-1}\mathbf1$, and $s_u=X_u^{-1}\mathbf1$, giving $\mu^0=1$. MaxVol uses $\rho=2$, five slices of the tableau, a skipped-column limit of 10, at most 128 checks and a maximum of 16 basis updates, and a pivot threshold of $10^{-7}$.

We use an adaptive centering parameter selection, choosing from $0.9$, $0.5$, or $0.1$, depending on the previous iteration's line search (LS) progress/direction quality. Each solve is then followed by iterative refinement with an adaptive target precision of $0.1\mu$. Termination of QIPM requires $\mu<10^{-4}$, with a limit of 100 iterations.

The experiments use CUDA-Q 0.15.1 with NVIDIA fp64 simulation. For the QSVT circuit, we exploit the implementation of QSVT by \texttt{CudaQ-Algorithms}. The experiments ran on an NVIDIA RTX PRO 6000 GPU with 97,887 MiB of reported memory. The maximum time allowance was set to 2 hours for each run.

We report complementarity, absolute original-problem primal feasibility, and the objective function value. The HiGHS optimal objective function values are $2.1516944594$, $1.3159193341$, and $0.8739215070$ for C, N, and L, respectively.

\subsection{QIPM convergence and comparison of realizations}
\label{subsec:results-qipm}

\begin{figure}[p]
\centering
\includegraphics[width=0.95\textwidth,trim=0 210.6 0 29,clip]{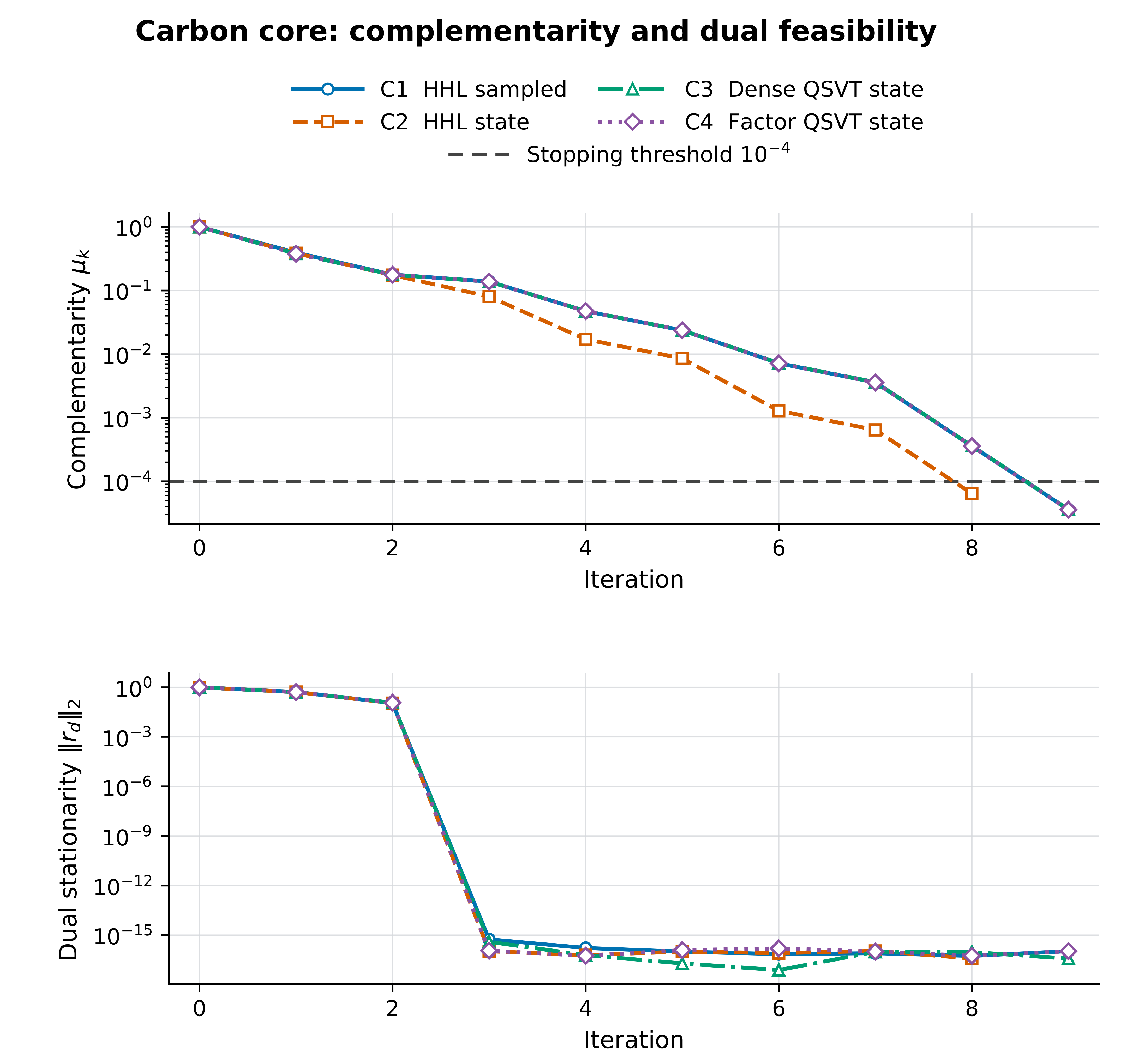}\\[0.5em]
\includegraphics[width=0.95\textwidth,trim=0 0 0 65,clip]{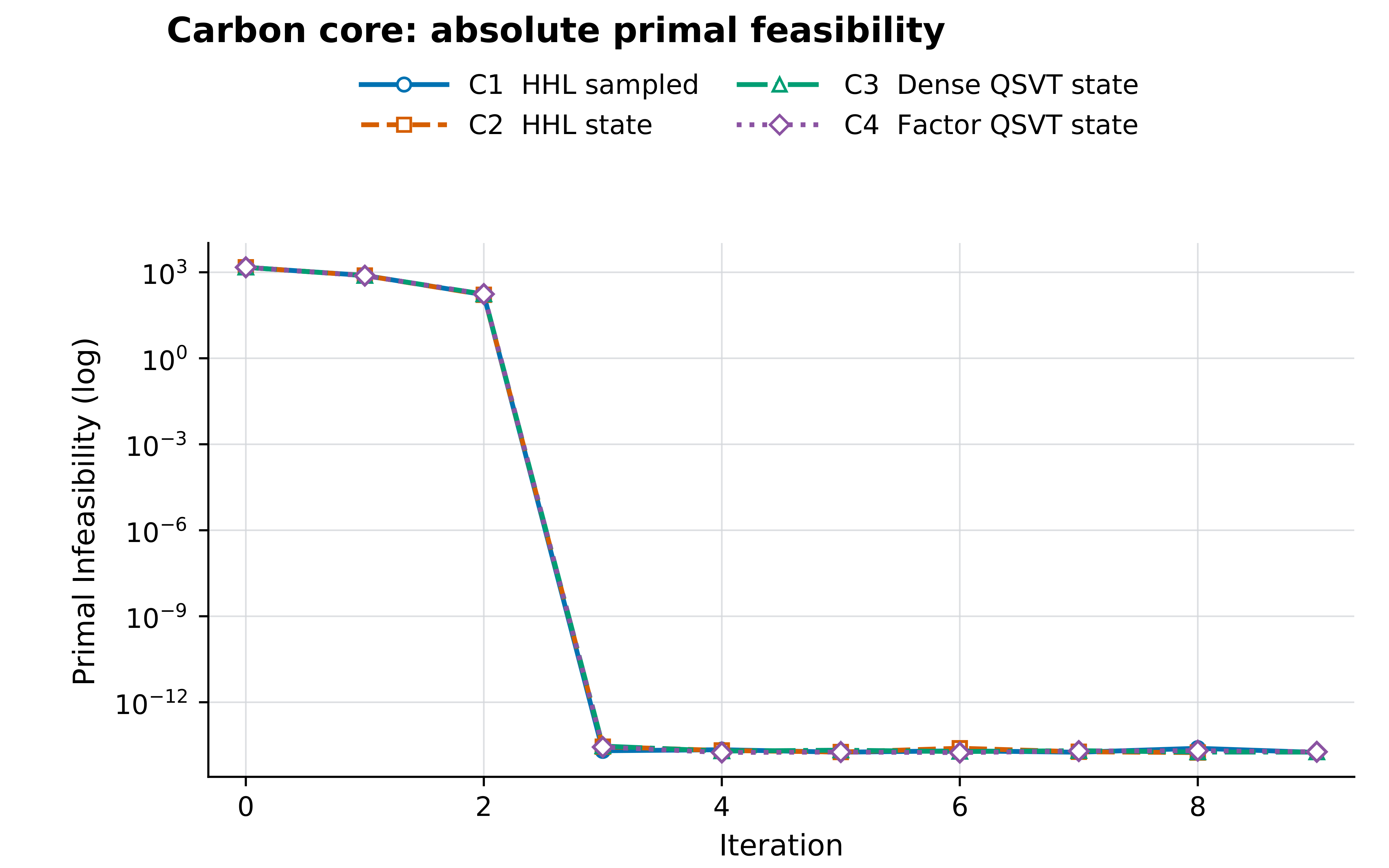}
\caption{Carbon core (C1, C2, C3, C4): complementarity (top) and absolute primal residual in the original equality coordinates (bottom). The dashed horizontal line marks $\mu=10^{-4}$. Iteration zero is the initial point; curves contain only recorded iterates.}
\label{fig:results-convergence}
\end{figure}

\begin{figure}[p]
\centering
\includegraphics[width=\textwidth,trim=0 0 0 29,clip]{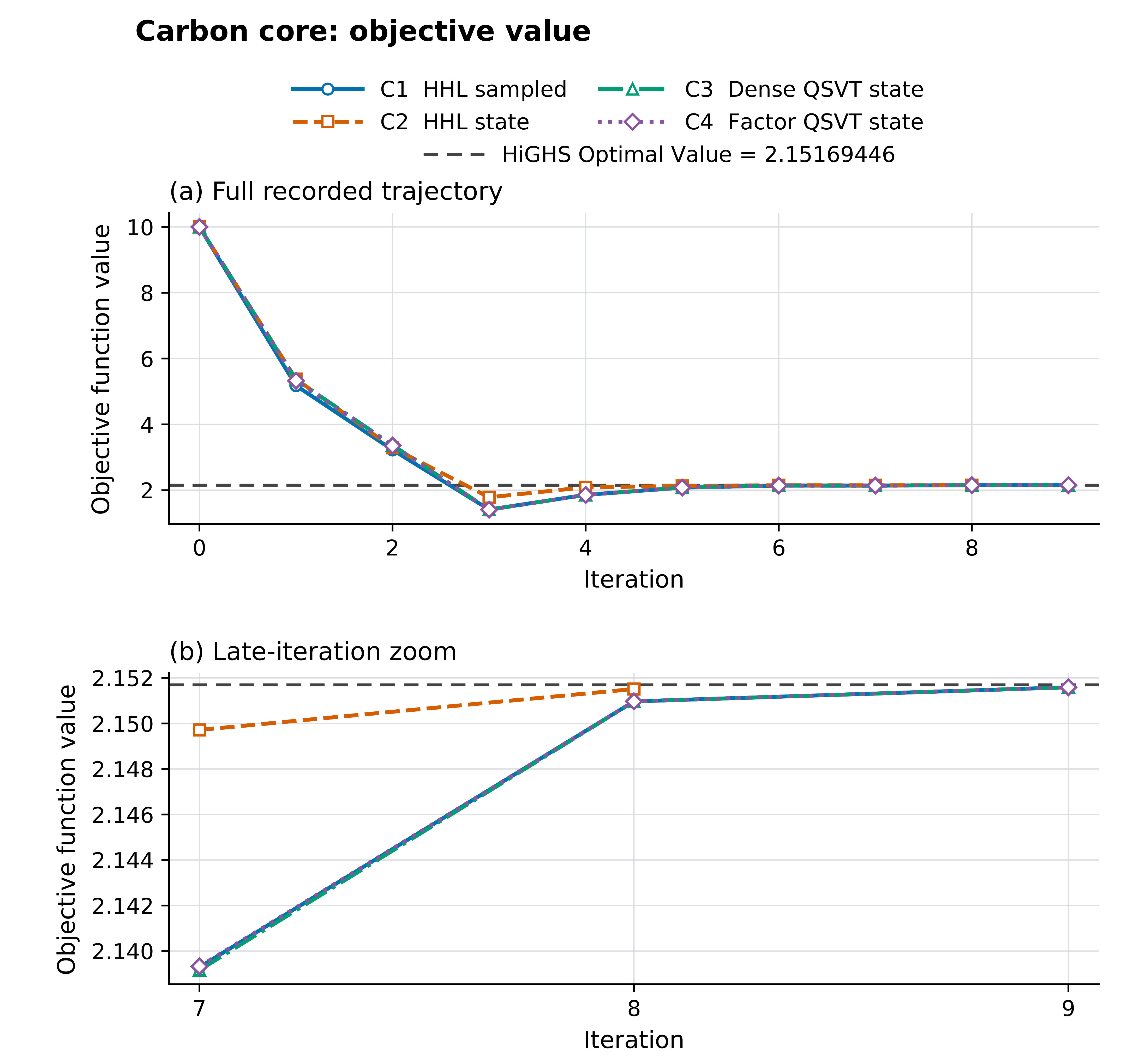}
\caption{Carbon core objective trajectories (C1, C2, C3, C4), with the HiGHS numerical optimum shown as a horizontal reference. The lower panel enlarges the recorded iterates with $k\geq7$. The plotted maximization objective is $f_{\mathrm{bio}}(x)=-c^Tx$ in the manuscript convention.}
\label{fig:results-objective-C}
\end{figure}

\begin{figure}[p]
\centering
\includegraphics[width=0.95\textwidth,trim=0 210.6 0 29,clip]{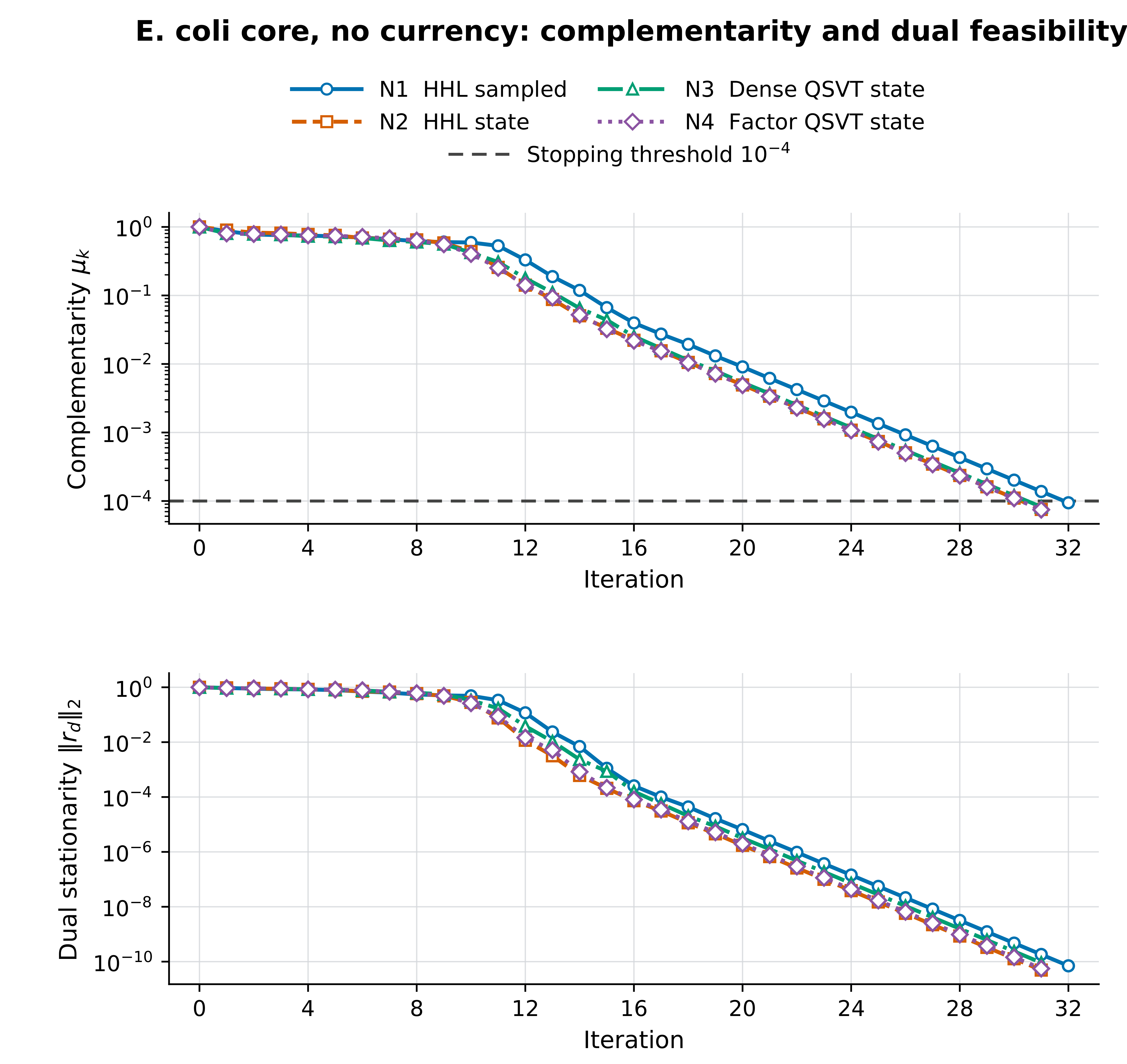}\\[0.5em]
\includegraphics[width=0.95\textwidth,trim=0 0 0 65,clip]{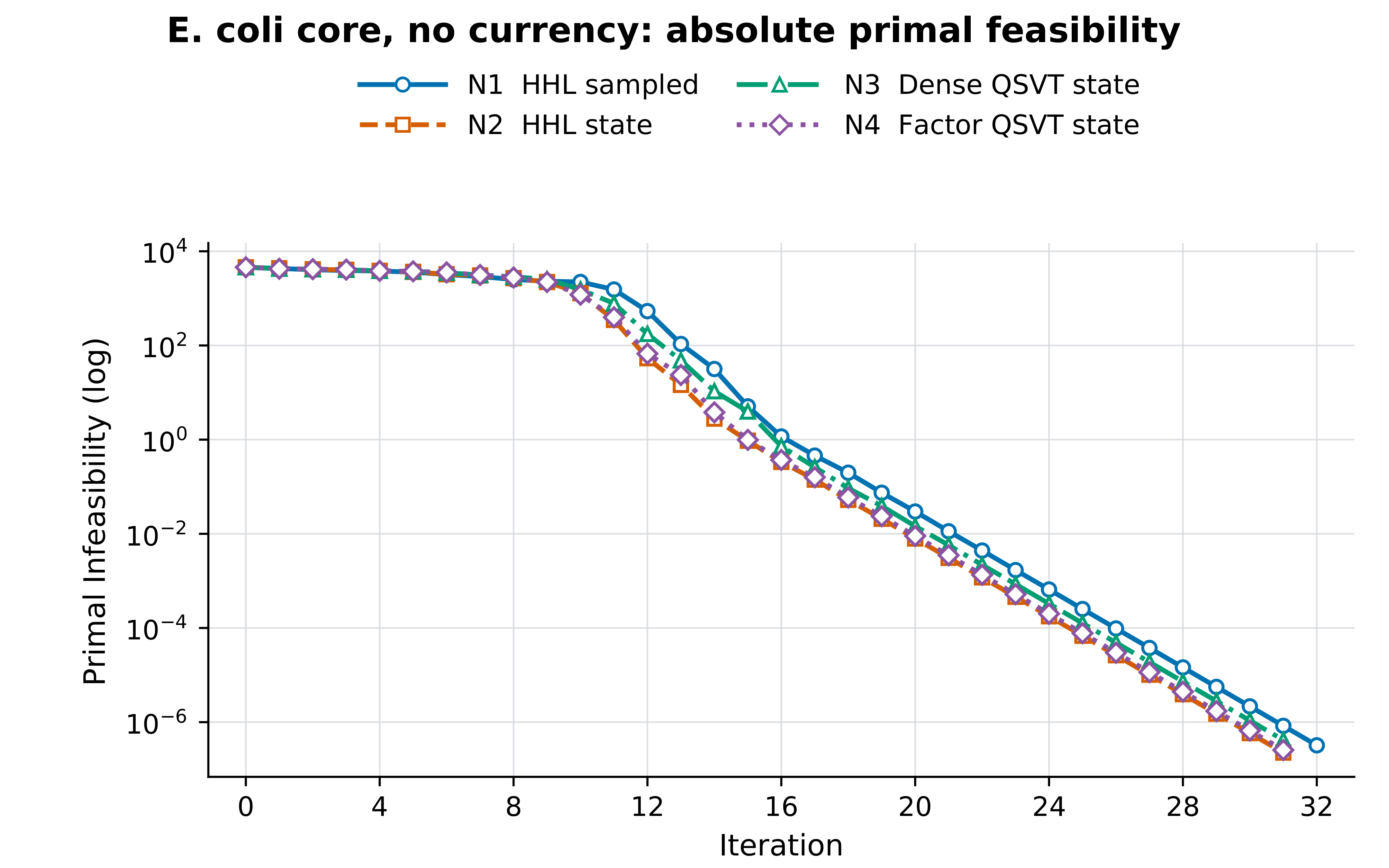}
\caption{No-currency \emph{E.\ coli} core (N1, N2, N3, N4): complementarity (top) and absolute original-problem primal residual (bottom). All four runs reach $\mu<10^{-4}$; their remaining equality infeasibility is shown on an unnormalized scale. Iteration zero is the initial point.}
\label{fig:results-convergence-N}
\end{figure}

\begin{figure}[p]
\centering
\includegraphics[width=\textwidth,trim=0 0 0 29,clip]{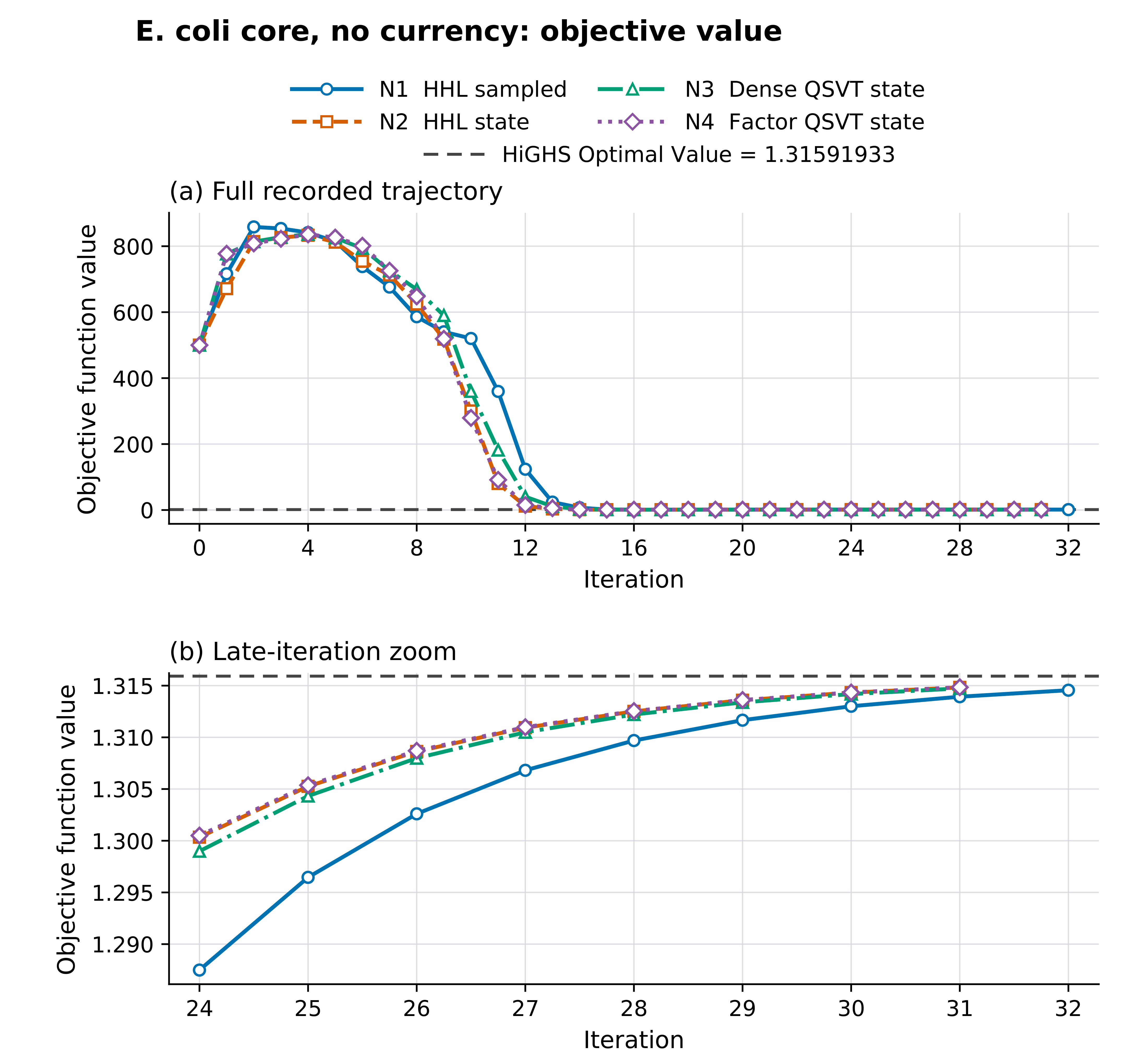}
\caption{No-currency \emph{E.\ coli} core objective trajectories (N1, N2, N3, N4). The lower panel shows the recorded iterates with $k\geq24$. The reference is the HiGHS numerical optimum for the biological maximization objective.}
\label{fig:results-objective-N}
\end{figure}

\begin{figure}[p]
\centering
\includegraphics[width=0.95\textwidth,trim=0 210.6 0 29,clip]{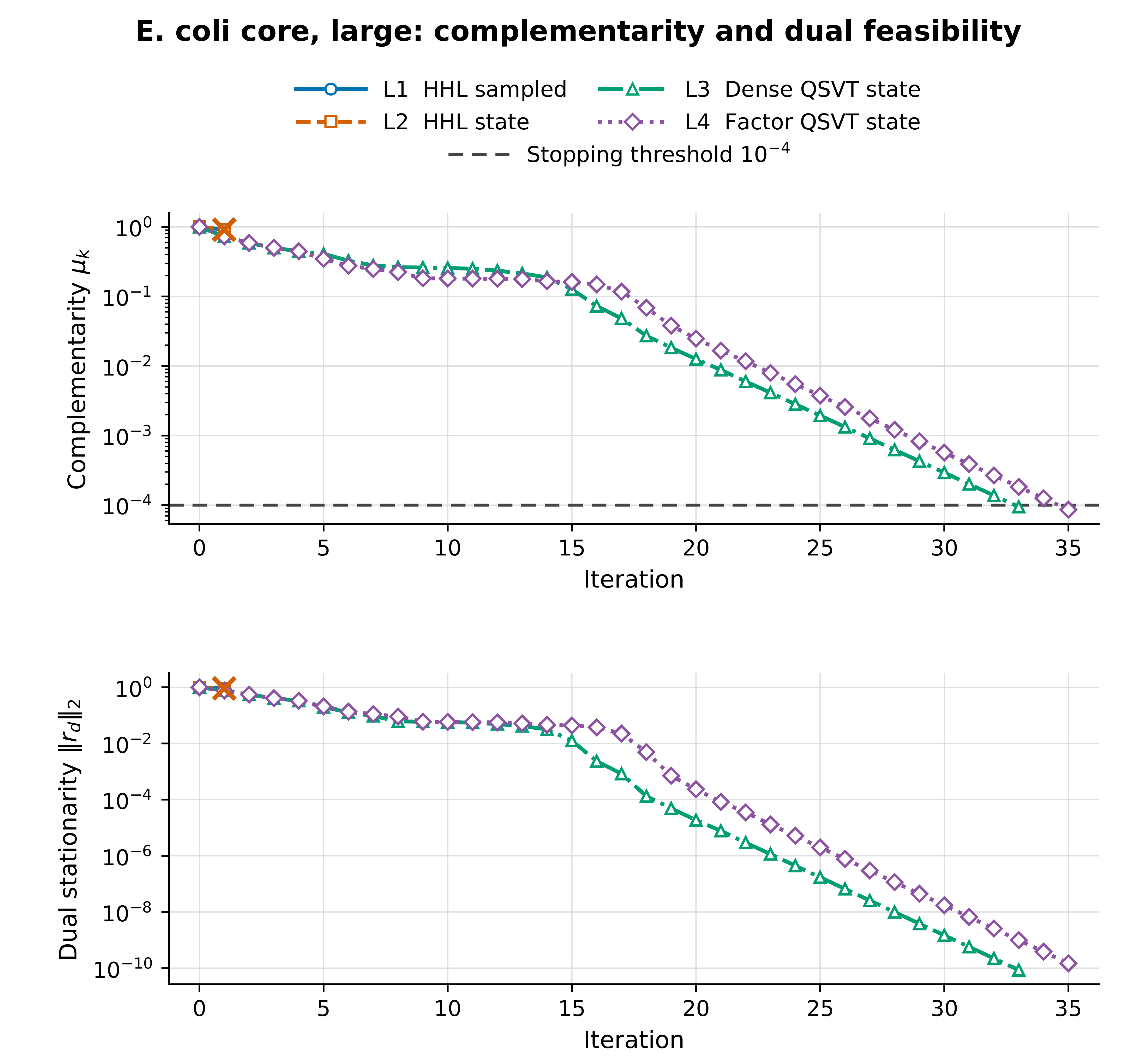}\\[0.5em]
\includegraphics[width=0.95\textwidth,trim=0 0 0 65,clip]{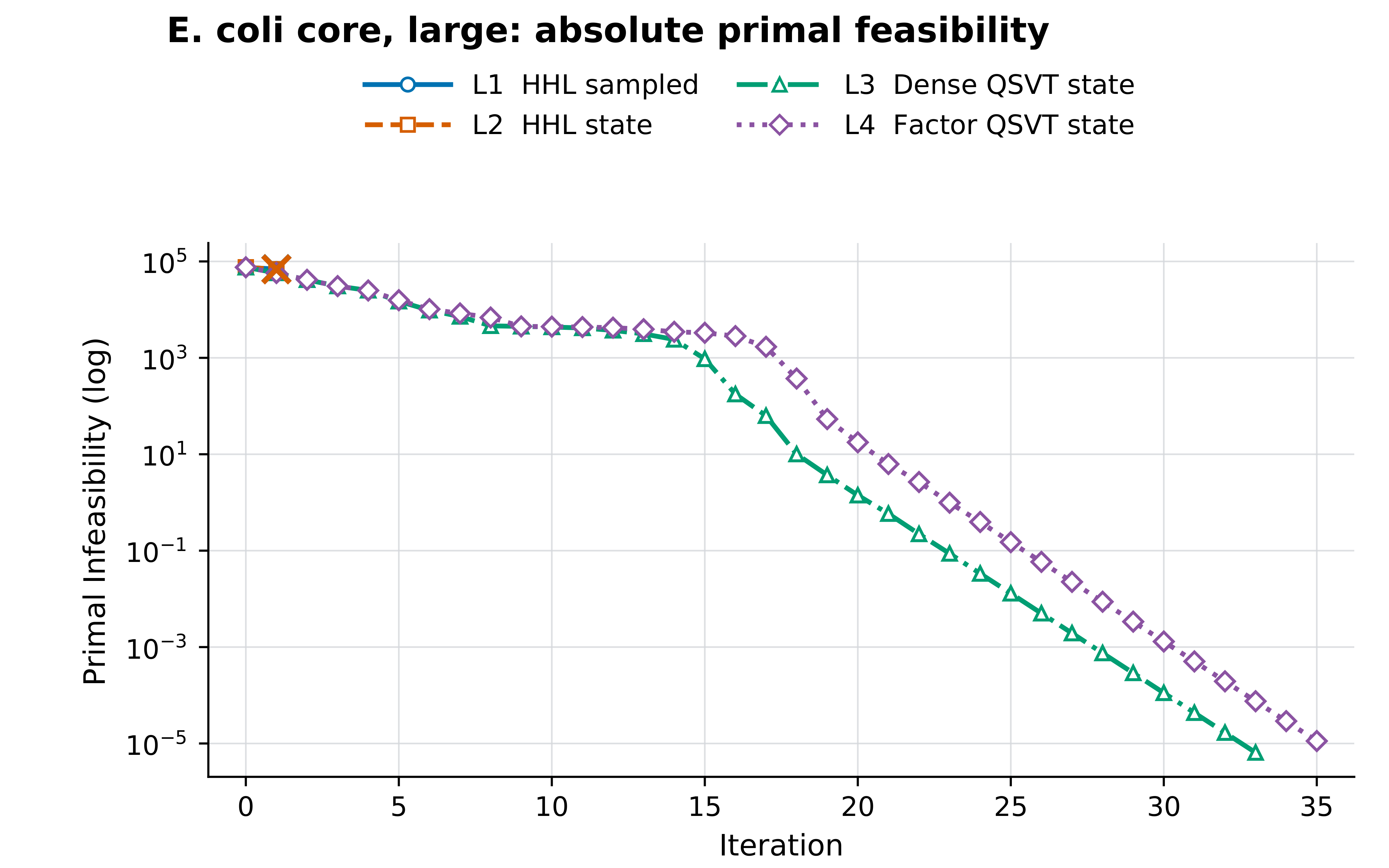}
\caption{Larger \emph{E.\ coli} core (L1, L2, L3, L4): complementarity (top) and absolute original-problem primal residual (bottom). Crosses mark the last recorded HHL iterates; both runs fail line search after one update. Dense and factor QSVT reach the complementarity target. Iteration zero is the initial point.}
\label{fig:results-convergence-L}
\end{figure}

\begin{figure}[p]
\centering
\includegraphics[width=\textwidth,trim=0 0 0 29,clip]{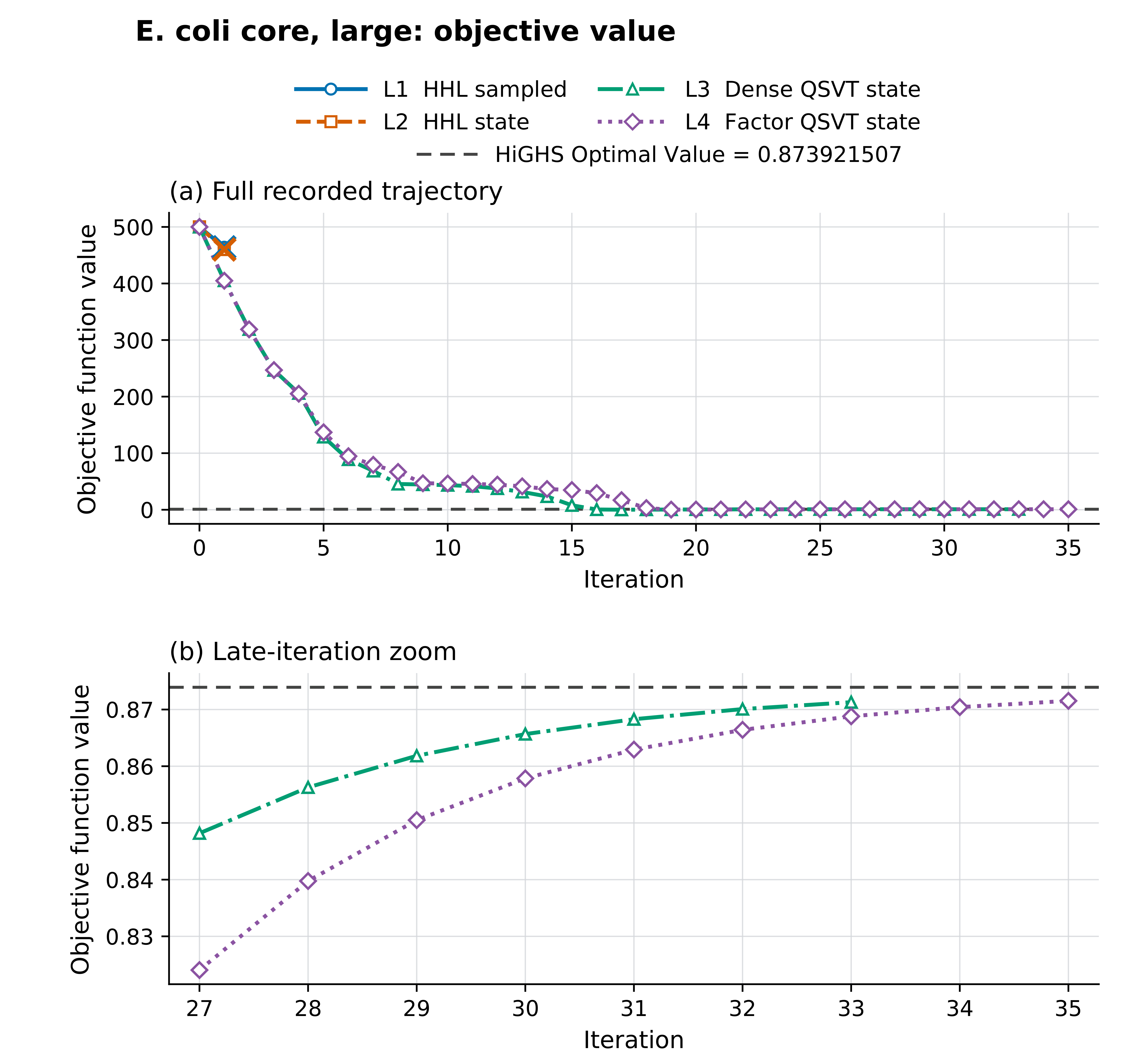}
\caption{Larger \emph{E.\ coli} core objective trajectories (L1, L2, L3, L4). HHL terminates while strongly infeasible; its high objective values are not improved feasible optima. The lower panel shows only the recorded QSVT iterates with $k\geq27$, together with the HiGHS numerical optimum.}
\label{fig:results-objective-L}
\end{figure}

Table~\ref{tab:results-outcomes} summarizes the twelve runs. All four methods reach the complementarity target on C in eight or nine iterations and on N in 31 or 32 iterations. On L, dense and factor QSVT reach it in 33 and 35 iterations, whereas both HHL implementations fail at line search after one update because the step length vanished to zero. Figures~\ref{fig:results-convergence}--\ref{fig:results-objective-L} show the corresponding complementarity, absolute primal-residual, and objective trajectories.

\begin{table}[!htbp]
\centering
\caption{Termination and final quality of the twelve runs. ``Target met'' means $\mu<10^{-4}$; ``LS failure'' denotes vanishing-step rejection. Wall time is the monitored total, including startup and unsuccessful work; it is not time to a solution for L1 and L2. $f_{\mathrm{bio}}(x)$ is the obtained objective function value.\\ \vspace{0.1mm}}
\label{tab:results-outcomes}
\footnotesize\setlength{\tabcolsep}{3.0pt}
\renewcommand{\arraystretch}{1.18}
\begin{tabular}{llcccccc}
\toprule
Run & Realization & Outcome & Iterations & Wall time [s] & Final $\mu$ & Primal Feasibility Error & $f_{\mathrm{bio}}(v)$\\
\midrule
C1 & HHL sampled & Target met & 9 & 45.14 & $3.59\!\times\!10^{-5}$ & $1.78\!\times\!10^{-14}$ & 2.151588 \\
C2 & HHL state & Target met & 8 & 15.11 & $6.43\!\times\!10^{-5}$ & $1.76\!\times\!10^{-14}$ & 2.151513 \\
C3 & Dense QSVT state & Target met & 9 & 10.10 & $3.62\!\times\!10^{-5}$ & $1.82\!\times\!10^{-14}$ & 2.151587 \\
C4 & Factor QSVT state & Target met & 9 & 15.11 & $3.58\!\times\!10^{-5}$ & $1.87\!\times\!10^{-14}$ & 2.151588 \\
\midrule
N1 & HHL sampled & Target met & 32 & 829.68 & $9.43\!\times\!10^{-5}$ & $3.22\!\times\!10^{-7}$ & 1.314558 \\
N2 & HHL state & Target met & 31 & 275.56 & $7.54\!\times\!10^{-5}$ & $2.26\!\times\!10^{-7}$ & 1.314830 \\
N3 & Dense QSVT state & Target met & 31 & 21.36 & $8.22\!\times\!10^{-5}$ & $4.18\!\times\!10^{-7}$ & 1.314733 \\
N4 & Factor QSVT state & Target met & 31 & 2367.41 & $7.47\!\times\!10^{-5}$ & $2.55\!\times\!10^{-7}$ & 1.314841 \\
\midrule
L1 & HHL sampled & LS failure & 1 & 3989.10 & $9.18\!\times\!10^{-1}$ & $6.92\!\times\!10^{4}$ & 463.935829 \\
L2 & HHL state & LS failure & 1 & 100.20 & $9.12\!\times\!10^{-1}$ & $6.88\!\times\!10^{4}$ & 460.121962 \\
L3 & Dense QSVT state & Target met & 33 & 140.23 & $9.44\!\times\!10^{-5}$ & $6.47\!\times\!10^{-6}$ & 0.871295 \\
L4 & Factor QSVT state & Target met & 35 & 4444.65 & $8.60\!\times\!10^{-5}$ & $1.12\!\times\!10^{-5}$ & 0.871530 \\
\bottomrule
\end{tabular}
\end{table}

Dense QSVT has the shortest recorded successful QIPM-loop time on each instance: $3.03$, $18.51$, and $133.61$ seconds of QSVT execution for C3, N3, and L3. On N, the corresponding times are $828.38$, $274.37$, and $2364.70$ seconds for sampled HHL, HHL state, and factor QSVT; factor QSVT takes $4438.76$ seconds on L. These observations favor dense QSVT for the larger simulations under the tested settings. The $E$ factor's improved conditioning does not necessarily compensate here for its different encoding and simulation costs.

In terms of quantum solution quality, both QSVT realizations have relative residuals below $10^{-2}$ on all three instances. On the initial L system, refinement requires 74 corrections for sampled HHL, four for HHL state, and one for each QSVT realization to meet the target $0.1$. QSVT therefore supplies more accurate initial directions in these tests; the evidence does not separate phase-resolution, product-formula, and readout errors into individual causes.

\clearpage

\section{Discussion} \label{sec:Discussion}

The results demonstrate how inexact quantum linear solves can be incorporated into a primal--dual IPM for bound-constrained linear optimization problems. This development builds on the QSVT-based metabolic optimization framework of \citet{JoshiKoyama2026}, which established a computational approach to quantum-assisted FBA using nullspace projection and adaptive regularization. Here, the B-MNES and MaxVol basis selection address the linear system structure within an inexact-infeasible method, while direction recovery controls how the quantum-solve error enters the Newton equations. Iterative refinement connects the accuracy of the quantum subroutine to the changing requirements of the IPM iteration. Together, these components extend the earlier application-oriented framework to a bounded optimization method with explicit residual identities and conditional convergence guarantees.

The shared carbon-core instance provides a useful point of comparison. The trajectory in Figure~5 of \citet{JoshiKoyama2026} spans 2,000 iterations, and their Table~1 reports a relative objective error of $9.7\times10^{-4}$ for the main-text experiment. In the present study, all four carbon-core runs reach the complementarity target in eight or nine iterations. In particular, the dense and factor QSVT runs C3 and C4 terminate after nine iterations, with relative objective differences from the HiGHS reference of approximately $5.0\times10^{-5}$ and $4.9\times10^{-5}$, respectively, and absolute primal residuals below $2\times10^{-14}$. These results extend the earlier proof of concept through a shorter IPM trajectory and a more accurate terminal solution on this instance. The comparison concerns the complete optimization procedures: initialization, barrier and step selection, stopping conditions, and simulation environments differ. It therefore does not isolate the contribution of an individual modification or establish a runtime speedup between the two studies.

Allowing an equality-infeasible initial point changes the interpretation of the objective trajectories. An early biological objective above the HiGHS reference is associated with substantial mass-balance error and does not represent a better feasible solution. The objective must therefore be considered together with primal feasibility and complementarity. Proposition~\ref{prop:bounded-residual-transfer} explains how the basis correction prevents the reduced-solve residual from adding an error term to the primal or dual feasibility equations. With a common step length, the existing feasibility residuals contract according to \eqref{eq:feasibility-residual-update}. The recorded direction-recovery checks agree with these identities to floating-point precision, providing numerical support for the algebra underlying the observed feasibility reduction.

The larger instances distinguish the tested QLSA realizations more clearly. All four methods reach the target on the no-currency instance, whereas only dense and factor QSVT do so on the largest instance. Both HHL realizations encounter a vanishing-step rejection after one update. Because this also occurs with direct-state extraction, sampling error alone cannot explain the observed failure. This failure could be attributed to our heuristic tomography procedure. The smaller residuals supplied by QSVT on the initial systems, together with the smaller initial refinement effort on the largest instance, support its use in these simulations. Dense QSVT also has the shortest recorded successful runtime on each instance. These observations motivate our choice of QSVT as problem dimension increases within this test set; they do not establish an intrinsic ordering of HHL and QSVT independently of phase resolution, polynomial approximation, encoding, and reconstruction settings.

The rectangular-factor results illustrate why improved conditioning must be assessed alongside the cost of realizing the quantum solve. The identity $\widehat M=EE^T$ gives $\kappa(E)=\sqrt{\kappa(\widehat M)}$ when the condition number of $E$ is defined using its nonzero singular values. Working with $E$ therefore avoids applying the inverse polynomial to the squared singular spectrum. Nevertheless, factor QSVT is slower than dense QSVT in the recorded runs. Its normalization, state preparation, padding, and encoding differ from those of the dense construction; for the no-currency instance, the padded factor has dimension $128\times128$, compared with $64\times64$ for the square system. The results thus establish the viability of the factor formulation while showing that its spectral benefit alone does not predict total simulation cost.

Iterative refinement allows low-precision quantum solves to contribute to progressively more accurate Newton directions. In the experiments, the final refinement target decreases to $0.1\mu$, and every returned refined solve meets its assigned target. This idea proves crucial in avoiding targeting high precision by QLSAs in practice.

The presented numerical demonstration is a simulation-based proof of concept. The QSVT runs use exact simulator amplitude extraction, and consequently do not measure the sampling and sign-recovery costs of a success-based readout. The HHL sampled runs include a different reconstruction burden, which must be retained when interpreting their runtimes. Each realization is represented by a single seeded trajectory, so the observed comparisons do not quantify run-to-run variability. Hardware resource assessment must additionally account for data preparation, quantum execution, successful readout, and repeated refinement calls, together with classical preprocessing and per-iteration work. The theoretical complexity statements and the measured simulator times address different cost models; these experiments do not establish an end-to-end quantum advantage.

\section{Conclusion} \label{sec:Conclusion}

We have developed an inexact-infeasible QIPM for bound-constrained linear optimization. The bounded Newton formulation, MaxVol preconditioning, and direction-recovery procedure provide a common framework for HHL and QSVT solves. Retaining the bound-dual directions before applying the primal correction confines the linear-solve inexactness to complementarity, while iterative refinement adapts the final solve accuracy to the progress of the IPM. The metabolic-network experiments extend the  QIPM-based FBA study of \citet{JoshiKoyama2026} and demonstrate successful integration of these components. QSVT reaches the prescribed complementarity target on all three instances and is the more effective choice among the tested realizations as dimension increases, with dense QSVT giving the shortest recorded simulation times.

Within metabolic network analysis, the motivating setting is the large-scale modeling of human metabolism, where repeated FBA solutions over many coupled organisms are required \cite{thiele2020wbm, magnusdottir2017agora, heinken2023agora2}. Quantum linear algebra with favorable scaling could extend the size of such models that can be analyzed. Since the size of the network enters the register size only logarithmically, even a bacterial genome-scale model such as \textit{E. coli} iJO1366 (1,805 metabolites $\times$ 2,583 reactions) \cite{orth2011ijo1366} would require only 11–12 system qubits. Whether such models can be solved efficiently will depend on encoding, state-preparation and readout costs, which the present framework provides a setting to test. Although FBA motivates the experiments, the method is designed for general bound-constrained LO. The same structure arises in capacitated minimum-cost flow, transportation and distribution, and linear production--inventory models with finite capacities~\cite{AhujaMagnantiOrlin1993}. Airline crew pairing provides another application through the LP relaxation of its set-partitioning formulation, where pairing variables lie between zero and one~\cite{VanceEtAl1997}; obtaining an integer crew schedule requires an additional discrete optimization procedure. Many NETLIB LP\footnote{\url{https://www.netlib.org/lp/index.html}} instances also include explicit variable bounds, often together with inequality or ranged constraints that can be expressed as equalities using slack variables. Applying the present two-sided formulation requires eliminating fixed variables and treating free or one-sided variables through a justified reformulation; the entire collection does not satisfy the stated assumptions without preprocessing.

These broader applications provide a natural basis for further evaluation. Extending the benchmarks beyond metabolic networks, enforcing the theoretical error budget throughout, and evaluating success-based QSVT reconstruction would connect the present numerical evidence more closely to the convergence and resource analysis. The current contribution establishes the bounded optimization framework and its numerical viability, while leaving hardware performance and large-scale computational advantage to subsequent study.

\section*{Acknowledgments}

Human Biology-Microbiome-Quantum Research Center (Bio2Q) is supported by World Premier International Research Center Initiative (WPI), MEXT, Japan. This work was also supported by the Center of Innovation for Sustainable Quantum AI (JST Grant Number JPMJPF2221). Mohammadhossein Mohammadisiahroudi was also supported by the UMBC Summer Research Faculty Fellowship (SURFF) grant for this project. Further, numerical experiments were conducted using resources provided by the Pittsburgh Supercomputing Center (PSC) and the University of Pittsburgh's GPU access for the Lehigh group in the scope of the Keystone AI \& Quantum Factory Exploratory Project.

OpenAI’s ChatGPT was used to assist with language editing and manuscript preparation, as well as
code development and debugging. All scientific ideas, mathematical formulations, numerical
results, and interpretations were developed or reviewed by the authors. The authors take
full responsibility for the accuracy and integrity of the manuscript, including its scientific
content, references, computational analyses, and final wording.

\bibliographystyle{plainnat}
\bibliography{references}

@article{Orth2010,
  author  = {Orth, Jeffrey D. and Thiele, Ines and Palsson, Bernhard {\O}.},
  title   = {What is flux balance analysis?},
  journal = {Nature Biotechnology},
  year    = {2010},
  volume  = {28},
  number  = {3},
  pages   = {245--248},
  doi     = {10.1038/nbt.1614}
}

@article{Mahadevan2002,
  author  = {Mahadevan, Ramkrishna and Edwards, Jeremy S. and Doyle, Francis J.},
  title   = {Dynamic Flux Balance Analysis of Diauxic Growth in {Escherichia coli}},
  journal = {Biophysical Journal},
  year    = {2002},
  volume  = {83},
  number  = {3},
  pages   = {1331--1340},
  doi     = {10.1016/S0006-3495(02)73903-9}
}

@article{JoshiKoyama2026,
  author  = {Joshi, Ashish and Koyama, Takahiko},
  title   = {Quantum algorithm for metabolic network analysis},
  journal = {Machine Learning with Applications},
  year    = {2026},
  volume  = {24},
  pages   = {100913},
  doi     = {10.1016/j.mlwa.2026.100913}
}

@article{Harrow2009,
  author  = {Harrow, Aram W. and Hassidim, Avinatan and Lloyd, Seth},
  title   = {Quantum Algorithm for Linear Systems of Equations},
  journal = {Physical Review Letters},
  year    = {2009},
  volume  = {103},
  number  = {15},
  pages   = {150502},
  doi     = {10.1103/PhysRevLett.103.150502}
}

@article{ChildsKothariSomma2017,
  author  = {Childs, Andrew M. and Kothari, Robin and Somma, Rolando D.},
  title   = {Quantum Algorithm for Systems of Linear Equations with Exponentially Improved Dependence on Precision},
  journal = {SIAM Journal on Computing},
  year    = {2017},
  volume  = {46},
  number  = {6},
  pages   = {1920--1950},
  doi     = {10.1137/16M1087072}
}

@inproceedings{Gilyen2019,
  author    = {Gily{\'e}n, Andr{\'a}s and Su, Yuan and Low, Guang Hao and Wiebe, Nathan},
  title     = {Quantum Singular Value Transformation and Beyond: Exponential Improvements for Quantum Matrix Arithmetics},
  booktitle = {Proceedings of the 51st Annual ACM SIGACT Symposium on Theory of Computing},
  series    = {STOC '19},
  year      = {2019},
  pages     = {193--204},
  publisher = {Association for Computing Machinery},
  address   = {New York, NY, USA},
  doi       = {10.1145/3313276.3316366}
}

@article{KerenidisPrakash2020,
  author  = {Kerenidis, Iordanis and Prakash, Anupam},
  title   = {A Quantum Interior Point Method for {LPs} and {SDPs}},
  journal = {ACM Transactions on Quantum Computing},
  year    = {2020},
  volume  = {1},
  number  = {1},
  pages   = {1--32},
  articleno = {5},
  doi     = {10.1145/3406306}
}

@article{Mohammadisiahroudi2024JOTA,
  author  = {Mohammadisiahroudi, Mohammadhossein and Fakhimi, Ramin and Terlaky, Tam{\'a}s},
  title   = {Efficient Use of Quantum Linear System Algorithms in Inexact Infeasible {IPMs} for Linear Optimization},
  journal = {Journal of Optimization Theory and Applications},
  year    = {2024},
  volume  = {202},
  number  = {1},
  pages   = {146--183},
  doi     = {10.1007/s10957-024-02452-z}
}

@article{Mohammadisiahroudi2025SIOPT,
  author  = {Mohammadisiahroudi, Mohammadhossein and Fakhimi, Ramin and Wu, Zeguan and Terlaky, Tam{\'a}s},
  title   = {An Inexact Feasible Interior Point Method for Linear Optimization with High Adaptability to Quantum Computers},
  journal = {SIAM Journal on Optimization},
  year    = {2025},
  volume  = {35},
  number  = {4},
  pages   = {2203--2233},
  doi     = {10.1137/23M1589414}
}

@article{mohammadisiahroudi2025improvements,
  title={Improvements to quantum interior point method for linear optimization},
  author={Mohammadisiahroudi, Mohammadhossein and Wu, Zeguan and Augustino, Brandon and Carr, Arielle and Terlaky, Tam{\'a}s},
  journal={ACM Transactions on Quantum Computing},
  volume={6},
  number={1},
  pages={1--24},
  year={2025},
  publisher={ACM New York, NY}
}

@article{harkness2026analysis,
  title={An analysis of iterative refinement for quantum linear system solvers},
  author={Harkness, Adrian and Mohammadisiahroudi, Mohammadhossein and Augustino, Brandon and Nannicini, Giacomo and Terlaky, Tam{\'a}s},
  journal={arXiv preprint arXiv:2609.10250},
  year={2026}
}

@book{AhujaMagnantiOrlin1993,
  author    = {Ahuja, Ravindra K. and Magnanti, Thomas L. and Orlin, James B.},
  title     = {Network Flows: Theory, Algorithms, and Applications},
  publisher = {Prentice Hall},
  address   = {Englewood Cliffs, NJ},
  year      = {1993},
  isbn      = {9780136175490}
}

@article{VanceEtAl1997,
  author  = {Vance, Pamela H. and Barnhart, Cynthia and Johnson, Ellis L. and Nemhauser, George L.},
  title   = {Airline Crew Scheduling: A New Formulation and Decomposition Algorithm},
  journal = {Operations Research},
  volume  = {45},
  number  = {2},
  pages   = {188--200},
  year    = {1997},
  doi     = {10.1287/opre.45.2.188}
}

@article{schork2020implementation,
  title={Implementation of an interior point method with basis preconditioning},
  author={Schork, Lukas and Gondzio, Jacek},
  journal={Mathematical Programming Computation},
  volume={12},
  number={4},
  pages={603--635},
  year={2020},
  publisher={Springer}
}

@article{thiele2010protocol,
  author  = {Thiele, Ines and Palsson, Bernhard {\O}.},
  title   = {A protocol for generating a high-quality genome-scale metabolic reconstruction},
  journal = {Nature Protocols},
  year    = {2010},
  volume  = {5},
  number  = {1},
  pages   = {93--121},
  doi     = {10.1038/nprot.2009.203}
}

@article{varma1994,
  author  = {Varma, Amit and Palsson, Bernhard {\O}.},
  title   = {Metabolic flux balancing: basic concepts, scientific and practical use},
  journal = {Bio/Technology},
  year    = {1994},
  volume  = {12},
  pages   = {994--998},
  doi     = {10.1038/nbt1094-994}
}

@article{thiele2020wbm,
  author  = {Thiele, Ines and Sahoo, Swagatika and Heinken, Almut and Hertel, Johannes and Heirendt, Laurent and Aurich, Maike K. and Fleming, Ronan M. T.},
  title   = {Personalized whole-body models integrate metabolism, physiology, and the gut microbiome},
  journal = {Molecular Systems Biology},
  year    = {2020},
  volume  = {16},
  number  = {5},
  pages   = {e8982},
  doi     = {10.15252/msb.20198982}
}

@article{magnusdottir2017agora,
  author  = {Magn{\'u}sd{\'o}ttir, Stefan{\'i}a and Heinken, Almut and Kutt, Laura and Ravcheev, Dmitry A. and Bauer, Eugen and Noronha, Alberto and Greenhalgh, Kacy and J{\"a}ger, Christian and Baginska, Joanna and Wilmes, Paul and Fleming, Ronan M. T. and Thiele, Ines},
  title   = {Generation of genome-scale metabolic reconstructions for 773 members of the human gut microbiota},
  journal = {Nature Biotechnology},
  year    = {2017},
  volume  = {35},
  number  = {1},
  note    = {Page range not verified; check via DOI},
  doi     = {10.1038/nbt.3703}
}

@article{heinken2023agora2,
  author  = {Heinken, Almut and Hertel, Johannes and Acharya, Geeta and Ravcheev, Dmitry A. and Nyga, Malgorzata and Okpala, Onyedika Emmanuel and Hogan, Marcus and Magn{\'u}sd{\'o}ttir, Stefan{\'i}a and Martinelli, Filippo and Nap, Bram and Preciat, German and Edirisinghe, Janaka N. and Henry, Christopher S. and Fleming, Ronan M. T. and Thiele, Ines},
  title   = {Genome-scale metabolic reconstruction of 7,302 human microorganisms for personalized medicine},
  journal = {Nature Biotechnology},
  year    = {2023},
  volume  = {41},
  number  = {9},
  pages   = {1320--1331},
  doi     = {10.1038/s41587-022-01628-0}
}

@article{orth2010ecoli,
  author  = {Orth, Jeffrey D. and Fleming, Ronan M. T. and Palsson, Bernhard {\O}.},
  title   = {Reconstruction and use of microbial metabolic networks: the core \textit{Escherichia coli} metabolic model as an educational guide},
  journal = {EcoSal Plus},
  year    = {2010},
  volume  = {4},
  number  = {1},
  doi     = {10.1128/ecosalplus.10.2.1}
}

@article{orth2011ijo1366,
  author  = {Orth, Jeffrey D. and Conrad, Tom M. and Na, Jessica and Lerman, Joshua A. and Nam, Hojung and Feist, Adam M. and Palsson, Bernhard {\O}.},
  title   = {A comprehensive genome-scale reconstruction of \textit{Escherichia coli} metabolism---2011},
  journal = {Molecular Systems Biology},
  year    = {2011},
  volume  = {7},
  pages   = {535},
  doi     = {10.1038/msb.2011.65}
}

@article{king2016bigg,
  author  = {King, Zachary A. and Lu, Justin and Dr{\"a}ger, Andreas and Miller, Philip and Federowicz, Stephen and Lerman, Joshua A. and Ebrahim, Ali and Palsson, Bernhard O. and Lewis, Nathan E.},
  title   = {{BiGG Models}: A platform for integrating, standardizing and sharing genome-scale models},
  journal = {Nucleic Acids Research},
  year    = {2016},
  volume  = {44},
  number  = {D1},
  pages   = {D515--D522},
  doi     = {10.1093/nar/gkv1049}
}

@article{costa2022,
  author  = {Costa, Pedro C. S. and An, Dong and Sanders, Yuval R. and Su, Yuan and Babbush, Ryan and Berry, Dominic W.},
  title   = {Optimal scaling quantum linear-systems solver via discrete adiabatic theorem},
  journal = {PRX Quantum},
  year    = {2022},
  volume  = {3},
  number  = {4},
  pages   = {040303},
  doi     = {10.1103/PRXQuantum.3.040303}
}

@article{mohammadisiahroudi2025quantum,
  title={Quantum computing inspired iterative refinement for semidefinite optimization: M. Mohammadisiahroudi et al.},
  author={Mohammadisiahroudi, Mohammadhossein and Augustino, Brandon and Sampourmahani, Pouya and Terlaky, Tam{\'a}s},
  journal={Mathematical Programming},
  pages={1--40},
  year={2025},
  publisher={Springer}
}

@article{wu2026quantum,
  title={A quantum dual logarithmic barrier method for linear optimization},
  author={Wu, Zeguan and Sampourmahani, Pouya and Mohammadisiahroudi, Mohammadhossein and Terlaky, Tam{\'a}s},
  journal={INFORMS Journal on Optimization},
  volume={8},
  number={3},
  pages={185--205},
  year={2026},
  publisher={INFORMS}
}

\end{document}